\documentclass[11pt]{amsart}

\usepackage[utf8]{inputenc}
\usepackage[T1]{fontenc}
\usepackage{lmodern}
\usepackage{amsmath,amssymb,amsthm,mathtools}
\usepackage[margin=1.2in]{geometry}
\usepackage{enumitem}
\usepackage{xcolor}
\usepackage{tikz}
\usepackage[colorlinks=true,linkcolor=blue!55!black,citecolor=blue!55!black,urlcolor=blue!55!black]{hyperref}

\newtheorem{mainthm}{Theorem}

\newtheorem{maincor}[mainthm]{Corollary}

\newtheorem{theorem}{Theorem}[section]
\newtheorem{proposition}[theorem]{Proposition}
\newtheorem{lemma}[theorem]{Lemma}

\newtheorem*{question}{Question}
\theoremstyle{remark}
\newtheorem{remark}[theorem]{Remark}

\numberwithin{equation}{section}
\newcommand{\N}{\mathbb{N}}
\newcommand{\Z}{\mathbb{Z}}
\newcommand{\M}{\mathcal{M}}
\newcommand{\cP}{\mathcal{P}}
\newcommand{\cQ}{\mathcal{Q}}
\newcommand{\cR}{\mathcal{R}}
\newcommand{\cA}{\mathcal{A}}
\newcommand{\cC}{\mathcal{C}}

\newcommand{\cE}{\mathcal{E}}
\newcommand{\cH}{\mathcal{H}}
\newcommand{\one}{\mathbf{1}}
\DeclareMathOperator{\diam}{diam}

\DeclareMathOperator{\conv}{conv}
\newcommand{\dimH}{\dim_{\mathrm{H}}}
\newcommand{\dimB}{\dim_{\mathrm{B}}}
\newcommand{\ldimB}{\underline{\dim}_{\mathrm{B}}}
\newcommand{\udimB}{\overline{\dim}_{\mathrm{B}}}
\newcommand{\mdimH}{\operatorname{mdim}_{\mathrm{H}}}
\newcommand{\umdimH}{\overline{\operatorname{mdim}}_{\mathrm{H}}}
\newcommand{\lmdimH}{\underline{\operatorname{mdim}}_{\mathrm{H}}}
\newcommand{\rid}{\underline{\operatorname{rid}}}
\newcommand{\mrid}{\underline{\operatorname{mrid}}}
\newcommand{\rdim}{\underline{\operatorname{rdim}}}
\newcommand{\umdimHL}{\overline{\operatorname{mdim}}{}^{L^1}_{\mathrm{H}}}

\begin{document}

\title{Mean Hausdorff dimension of full shifts}

\author{Chunlin Liu}
\address{School of Mathematical Sciences, Dalian University of Technology, Dalian, 116024, P.R. China}
\email{chunlinliu@mail.ustc.edu.cn}

\author{Gustavo Pessil}
\address{Institute of Mathematics, Polish Academy of Sciences, ul.~\'Sniadeckich 8, 00-656 Warszawa, Poland}
\email{gustavo.pessil@outlook.com}

\author{Ruxi Shi}
\address{Shanghai Center for Mathematical Sciences, Jiangwan Campus, Fudan University,\newline 2005 Songhu Road, Shanghai, China}
\email{ruxishi@fudan.edu.cn}

\author{Adam \'Spiewak}
\address{Institute of Mathematics, Polish Academy of Sciences, ul.~\'Sniadeckich 8, 00-656 Warszawa, Poland}
\email{aspiewak@impan.pl}


\begin{abstract}
We compute the mean Hausdorff dimension of the full shift $(K^{\Z},\sigma)$ over an arbitrary compact metric space $K$: it equals the supremum of the lower R\'enyi information dimensions of the Borel probability measures on $K$. The upper bound follows from a general inequality, valid for every topological dynamical system, between the upper mean Hausdorff dimension and the supremum of the mean R\'enyi information dimensions of its invariant measures. The lower bound relies on our main tool, a multiscale block Frostman lemma, which produces measures on long blocks of symbols satisfying Frostman-type bounds at many scales simultaneously, and whose proof uses ideas from large deviation theory. As a consequence, the mean Hausdorff dimension of the full shift over a countable compact alphabet is either $0$ or $\infty$, and both values occur; this answers a question of Tsukamoto in the negative. We also relate the two values to the covering numbers of the alphabet: finite lower box dimension of a countable alphabet forces the mean Hausdorff dimension to vanish, whereas a summability condition on the branching numbers forces it to be infinite. We show that, outside these two regimes, the branching numbers do not determine which of the two values occurs.
\end{abstract}

\maketitle

\section{Introduction}\label{sec:intro}

\subsection{Dimensions of full shifts}

Mean dimension is a topological invariant of dynamical systems introduced by Gromov \cite{Gro99} and developed systematically by Lindenstrauss and Weiss \cite{LW00}. Roughly speaking, it counts the number of parameters per unit of time needed to describe the orbits of a system, and it is the relevant invariant for systems of infinite topological entropy, about which entropy theory gives no information. Alongside mean dimension, several related invariants have been introduced, both as tools for computing it and as objects of independent interest: the \emph{metric mean dimension} of Lindenstrauss and Weiss \cite{LW00}, the \emph{mean Hausdorff dimension} of Lindenstrauss and Tsukamoto \cite{LT19} and, more recently, the \emph{dynamical dimension} of Meyerovitch \cite{Mey26}, motivated by the problem of embedding dynamical systems into shifts over cubes.

The simplest systems of infinite entropy are full shifts. Given a compact metric space $(K,d)$, which we refer to as the \emph{alphabet}, consider the product space $K^{\Z}$ with the metric
\begin{equation}\label{eq:D}
D(x,y)=\sum_{i\in\Z}\frac{d(x_i,y_i)}{2^{|i|}},\qquad x=(x_i)_{i\in\Z},\ y=(y_i)_{i\in\Z}\in K^{\Z},
\end{equation}
which induces the product topology, and the left shift $\sigma\colon K^{\Z}\to K^{\Z}$, $\sigma\big((x_i)_{i\in\Z}\big)=(x_{i+1})_{i\in\Z}$. We call $(K^{\Z},D,\sigma)$ the \emph{full shift} over $K$. A basic problem is to express the dimension-type invariants of the full shift in terms of the alphabet, and for the invariants mentioned above this has been done. Denote by $\dim$ the topological (covering) dimension and by $\udimB$ the upper box dimension. Then
\begin{align}
\operatorname{mdim}(K^{\Z},\sigma)&=\begin{cases}\dim K,&\text{if }\dim(K\times K)=2\dim K,\\ \dim K-1,&\text{if }\dim(K\times K)=2\dim K-1,\end{cases}\label{eq:Tsu}\\[3pt]
\overline{\operatorname{mdim}}_{\mathrm{M}}(K^{\Z},D,\sigma)&=\udimB(K,d),\label{eq:VV}\\[3pt]
\operatorname{Ddim}(K^{\Z},\sigma)&=\dim K,\label{eq:Shi}
\end{align}
where $\operatorname{mdim}$ is the mean dimension, $\overline{\operatorname{mdim}}_{\mathrm{M}}$ the upper metric mean dimension and $\operatorname{Ddim}$ Meyerovitch's dynamical dimension. Formula \eqref{eq:Tsu} is due to Tsukamoto \cite[Theorem~1.1]{Tsu19} and holds for every finite-dimensional alphabet $K$; as $2\dim K-1\le\dim(K\times K)\le2\dim K$ for such $K$ (see \cite{Tsu19}), it covers all cases (in the terminology of \cite{Tsu19}, $K$ is of \emph{basic type} in the first case and of \emph{exceptional type} in the second). Formula \eqref{eq:VV} was proved by Velozo and Velozo \cite{VV17}, and formula \eqref{eq:Shi}, in which both sides may be infinite, by Shi \cite[Theorem~7.2]{Shi26}. The purpose of this paper is to obtain a formula of the same kind for the mean Hausdorff dimension.

\subsection{Tsukamoto's question}

Mean Hausdorff dimension is a dynamical analogue of Hausdorff dimension. Given a compact metric space $(X,d)$ and a continuous map $T\colon X\to X$, the upper and lower mean Hausdorff dimensions of $(X,d,T)$ are
\begin{align*}
\umdimH(X,d,T)&=\lim_{\varepsilon\to0}\limsup_{N\to\infty}\frac{\dimH(X,d_N,\varepsilon)}{N},\\
\lmdimH(X,d,T)&=\lim_{\varepsilon\to0}\liminf_{N\to\infty}\frac{\dimH(X,d_N,\varepsilon)}{N}.
\end{align*}
Here $\dimH(X,d_N,\varepsilon)$ is the Hausdorff dimension of $X$ at scale $\varepsilon$ with respect to the Bowen metric $d_N(x,y)=\max_{0\le n<N}d(T^nx,T^ny)$; see Section~\ref{sec:prelim}. When $\lmdimH$ and $\umdimH$ coincide, we denote their common value by $\mdimH$. Mean Hausdorff dimension was introduced by Lindenstrauss and Tsukamoto \cite{LT19} as a key tool in their double variational principle for mean dimension, and it always lies between the mean dimension and the metric mean dimension \cite[Proposition~3.2]{LT19}.

If the alphabet $K$ is countable, then $\dim K=0$, and therefore, by \eqref{eq:Tsu} and \eqref{eq:Shi}, both the mean dimension and the dynamical dimension of the full shift vanish. The metric mean dimension, on the other hand, can be positive. For instance, for the alphabet
\[
K_\ast=\{0\}\cup\{1/n:\ n\ge1\}\subset[0,1]
\]
with the Euclidean metric, the metric mean dimension of the full shift equals $\dimB(K_\ast)=1/2$ \cite[Example~1.4]{LT19}, in accordance with \eqref{eq:VV}. Nevertheless, Tsukamoto \cite[Example~2.4 and Appendix]{Tsu25} showed that the mean Hausdorff dimension of the full shift over $K_\ast$ is zero (see also \cite[Example~1.4]{LT19}, where it is shown that every invariant measure on $K_\ast^{\Z}$ has zero rate distortion dimension). This is in accordance with the fact that countable sets have zero Hausdorff dimension, and it led Tsukamoto to ask the following question \cite[Appendix]{Tsu25}.\footnote{In \cite{Tsu25} the one-sided full shift over $K$ is considered. All our results hold both for one-sided and for two-sided full shifts; see Remark~\ref{rem:one-sided}.}

\begin{question}[Tsukamoto]
Let $(K,d)$ be a countable compact metric space. Is the mean Hausdorff dimension of the full shift over $K$ equal to zero?
\end{question}

\subsection{Main results}

In this paper we answer Tsukamoto's question in the negative. We obtain a formula for the mean Hausdorff dimension of the full shift over an arbitrary compact metric alphabet, in terms of the R\'enyi information dimensions of the probability measures on the alphabet. Here and below, $\log$ is the logarithm in base $2$, and $\M(K)$ denotes the set of Borel probability measures on $K$. For $\mu\in\M(K)$ and $\varepsilon>0$, let $H_\mu(\varepsilon)$ be the infimum of the Shannon entropies $H_\mu(\cQ)=-\sum_{Q\in\cQ}\mu(Q)\log\mu(Q)$ over all finite Borel partitions $\cQ$ of $K$ into sets of diameter at most $\varepsilon$. The \emph{lower R\'enyi information dimension} \cite{Ren59} of $\mu$ is
\[
\rid(K,d,\mu)=\liminf_{\varepsilon\to0}\frac{H_\mu(\varepsilon)}{\log(1/\varepsilon)}.
\]

\begin{mainthm}\label{thm:A}
Let $(K,d)$ be a compact metric space. Then
\[
\mdimH(K^{\Z},D,\sigma)=\sup_{\mu\in\M(K)}\rid(K,d,\mu).
\]
\end{mainthm}

Part of the statement is that the lower and upper mean Hausdorff dimensions of a full shift always coincide. Theorem~\ref{thm:A} may be regarded as a variational principle: it expresses a dynamical quantity of the full shift as the supremum of a static, measure-theoretic quantity of the alphabet.

The proof of the upper bound in Theorem~\ref{thm:A} relies on a general inequality, valid for every \emph{topological dynamical system} (t.d.s.)~$(X,d,T)$, that is, a compact metric space $(X,d)$ together with a continuous map $T\colon X\to X$. It involves the dynamical counterpart of the R\'enyi information dimension \cite{GS21}: for a $T$-invariant measure $\mu$, the \emph{lower mean R\'enyi information dimension} $\mrid(X,d,T,\mu)$ is defined as $\rid(X,d,\mu)$, with the Shannon entropy $H_\mu(\cP)$ of a partition $\cP$ replaced by its Kolmogorov--Sinai entropy $h_\mu(T,\cP)$; see Section~\ref{subsec:rid}. We write $\M_T(X)$ for the set of $T$-invariant measures in $\M(X)$.

\begin{mainthm}\label{thm:B}
Let $(X,d,T)$ be a topological dynamical system. Then
\[
\umdimH(X,d,T)\le\sup_{\mu\in\M_T(X)}\mrid(X,d,T,\mu).
\]
\end{mainthm}

Theorem~\ref{thm:B} was motivated by an inequality of Lindenstrauss and Tsukamoto. Let
\[
\bar d_N(x,y)=\frac1N\sum_{n=0}^{N-1}d(T^nx,T^ny),
\]
and define the \emph{upper $L^1$ mean Hausdorff dimension} $\umdimHL(X,d,T)$ as $\umdimH(X,d,T)$, with the Bowen metrics $d_N$ replaced by $\bar d_N$. Lindenstrauss and Tsukamoto \cite[Theorem~4.9]{LT19} proved that
\begin{equation}\label{eq:LT}
\umdimHL(X,d,T)\le\sup_{\mu\in\M_T(X)}\rdim(X,d,T,\mu),
\end{equation}
where $\rdim(X,d,T,\mu)$ is the lower rate distortion dimension of $\mu$, defined through the rate distortion function of $\mu$ with respect to the average distortion $\bar d_N$ \cite{LT18,LT19}. As $\bar d_N\le d_N$, the $L^1$ mean Hausdorff dimension never exceeds the mean Hausdorff dimension, and the two coincide if $(X,d)$ has the \emph{tame growth of covering numbers} \cite[Lemma~4.6]{LT19}, that is, if $\lim_{\varepsilon\to0}\varepsilon^\delta\log\#(X,d,\varepsilon)=0$ for every $\delta>0$, where $\#(X,d,\varepsilon)$ is the maximal cardinality of an $\varepsilon$-separated subset of $X$.\footnote{In \cite[Definition~3.8]{LT19} this condition is formulated with the minimal cardinality of an open cover of $X$ by sets of diameter less than $\varepsilon$ in place of $\#(X,d,\varepsilon)$; by \cite[(2.1)]{LT19}, the two formulations are equivalent.} Under this assumption, \eqref{eq:LT} thus bounds $\umdimH(X,d,T)$ by the supremum of the lower rate distortion dimensions of invariant measures \cite[Theorem~3.11]{LT19}. Theorem~\ref{thm:B} replaces the rate distortion dimension by the mean R\'enyi information dimension. This gives a weaker bound, since $\rdim(X,d,T,\mu)\le\mrid(X,d,T,\mu)$ for every $\mu\in\M_T(X)$ (a partition of diameter less than $\varepsilon$ provides a code with distortion less than $\varepsilon$), but the tame growth assumption is no longer needed. This is what allows us to deal with arbitrary compact alphabets in Theorem~\ref{thm:A}. Our proof of Theorem~\ref{thm:B} follows the strategy of \cite{LT19}; see the beginning of Section~\ref{sec:B}.

To deduce the upper bound of Theorem~\ref{thm:A} from Theorem~\ref{thm:B}, we show in Proposition~\ref{prop:mrid-rid} that $\mrid(K^{\Z},D,\sigma,\nu)\le\rid(K,d,(\pi_0)_*\nu)$ for every $\nu\in\M_\sigma(K^{\Z})$.

\emph{The main tool: a multiscale block Frostman lemma.} The lower bound in Theorem~\ref{thm:A} is the most delicate part of the paper. Frostman's lemma turns a lower bound on the Hausdorff dimension of a space into a measure giving small mass to all sets of small diameter. To bound the mean Hausdorff dimension of $K^{\Z}$ from below, we need instead measures on long blocks $K^N$ which give small mass to sets of small diameter at many scales simultaneously, with exponents governed by the entropy of a given measure $\lambda\in\M(K)$ rather than by a dimension. They are provided by our main technical result, a \emph{multiscale block Frostman lemma} (Proposition~\ref{prop:block-frostman}). Roughly speaking, given $\lambda\in\M(K)$, $\varepsilon>0$, finitely many dyadic scales $2^{-r_1},\dots,2^{-r_J}$ at which $\lambda$ has large entropy, and a block length $N$ which is large in terms of $J$, it produces a finitely supported probability measure $\Theta$ on $K^N$ such that
\[
\Theta(B)\lesssim2^{-(1-\varepsilon)N\,H_\lambda(2^{-r_j})}
\]
for every $1\le j\le J$ and every set $B\subset K^N$ whose coordinate projections have diameter at most $2^{-r_j}$. The measure $\Theta$ is the $N$-fold product of a suitable finitely supported measure, conditioned on a set of typical blocks. Its construction combines a convex description of the entropy of a measure at a given scale with a fixed point argument, which makes all scales compatible, and with ideas from large deviation theory, which show that atypical blocks are exponentially rare, simultaneously at all scales. Extending these measures to $K^{\Z}$ by product measures on the remaining coordinates, with block lengths $N\to\infty$ and a number of scales growing logarithmically with $N$, we obtain measures satisfying Frostman-type estimates for the Bowen metrics $D_N$ at all small scales, and the lower bound follows from the mass distribution principle.

\begin{remark}\label{rem:B-equality}
For full shifts, equality holds in Theorem~\ref{thm:B}. Indeed, by Proposition~\ref{prop:mrid-rid}, Theorem~\ref{thm:A} and Theorem~\ref{thm:B},
\begin{align*}
\sup_{\nu\in\M_\sigma(K^{\Z})}\mrid(K^{\Z},D,\sigma,\nu)&\le\sup_{\mu\in\M(K)}\rid(K,d,\mu)=\mdimH(K^{\Z},D,\sigma)\\
&\le\sup_{\nu\in\M_\sigma(K^{\Z})}\mrid(K^{\Z},D,\sigma,\nu),
\end{align*}
so that the suprema appearing in Theorems~\ref{thm:A} and~\ref{thm:B} coincide for full shifts.
\end{remark}

Since countable sets have zero Hausdorff dimension, one might expect the supremum in Theorem~\ref{thm:A} to vanish for countable alphabets. This is not the case. Instead, the following dichotomy holds.

\begin{maincor}\label{cor:C}
\textup{(1)} If $(K,d)$ is a countable compact metric space, then
\[
\sup_{\mu\in\M(K)}\rid(K,d,\mu)\in\{0,\infty\}.
\]
Consequently, $\mdimH(K^{\Z},D,\sigma)\in\{0,\infty\}$.

\textup{(2)} There exists a countable compact metric space $(K,d)$ such that $\mdimH(K^{\Z},D,\sigma)=\infty$.
\end{maincor}

In particular, the answer to Tsukamoto's question is negative. The dichotomy in (1) holds because every probability measure on a countable space is purely atomic, and a purely atomic measure with positive lower R\'enyi information dimension can be reweighted so as to make its dimension infinite (Lemma~\ref{lem:boost}). The alphabet in (2) can be chosen to be homeomorphic to $K_\ast$ (Theorem~\ref{thm:F} below); thus whether the mean Hausdorff dimension of a full shift vanishes depends on the metric of the alphabet, not only on its topology.

The supremum in Theorem~\ref{thm:A} is controlled by the classical dimensions of the alphabet.

\begin{remark}\label{rem:box}
For every compact metric space $(K,d)$ we have
\[
\dimH(K,d)\le\sup_{\mu\in\M(K)}\rid(K,d,\mu)\le\ldimB(K,d),
\]
see Lemma~\ref{lem:box}. Hence $\dimH(K,d)\le\mdimH(K^{\Z},D,\sigma)\le\ldimB(K,d)$. In particular, $\mdimH(K^{\Z},D,\sigma)=\dimH(K,d)$ whenever $\dimH(K,d)=\ldimB(K,d)$, as is the case, for instance, for compact Riemannian manifolds. These inequalities were obtained by Muentes, Becker, Baraviera and Scopel \cite[Theorem~3.6]{MBBS24}, who conjectured that the first one is always an equality. Corollary~\ref{cor:C}(2) disproves this conjecture: countable compact spaces have zero Hausdorff dimension, while the mean Hausdorff dimension of the full shift over such a space can be infinite.
\end{remark}

To understand which of the two values in Corollary~\ref{cor:C}(1) occurs for a given countable alphabet, it is natural to ask whether the mean Hausdorff dimension of the full shift can be read off from the covering numbers of the alphabet. Combining Remark~\ref{rem:box} with Corollary~\ref{cor:C}(1) we obtain the following.

\begin{maincor}\label{cor:D}
Let $(K,d)$ be a countable compact metric space with $\ldimB(K,d)<\infty$. Then
\[
\mdimH(K^{\Z},D,\sigma)=0.
\]
\end{maincor}

Corollary~\ref{cor:D} contains Tsukamoto's example, since $\dimB(K_\ast)=1/2$. More generally, it shows that $\mdimH(K^{\Z},D,\sigma)=0$ for every countable compact subset $K$ of a Euclidean space (or, more generally, of a doubling metric space), since such sets have finite upper box dimension. Thus a countable alphabet whose full shift has positive mean Hausdorff dimension must have infinite lower box dimension.

\begin{remark}\label{rem:box-infinite}
The converse fails: a countable alphabet of infinite lower box dimension may have a full shift of zero mean Hausdorff dimension (Theorem~\ref{thm:F} below). In order to formulate a condition which does guarantee infinite mean Hausdorff dimension, let $\#(K,d,\varepsilon)$ denote the maximal cardinality of an $\varepsilon$-separated subset of $K$ (a set whose distinct points are at distance at least $\varepsilon$), and let
\[
b_m=\log\#(K,d,2^{-m}),\qquad m\ge0,
\]
be the \emph{branching numbers} of $(K,d)$. Then $\ldimB(K,d)=\liminf_mb_m/m$, and, if $K$ has at least two points, the lower box dimension of $(K,d)$ is infinite if and only if
\[
\frac{2^k}{b_{2^k}}\longrightarrow0\qquad\text{as }k\to\infty
\]
(Lemma~\ref{lem:dyadic}). What is enough to ensure that $\mdimH(K^{\Z},D,\sigma)=\infty$ is that this sequence decays so fast that it is summable.
\end{remark}

\begin{maincor}\label{cor:E}
Let $(K,d)$ be a compact metric space with at least two points. If
\[
\sum_{k}\frac{2^k}{b_{2^k}}<\infty,\qquad\text{or equivalently}\qquad\sum_{m}\frac{1}{b_m}<\infty,
\]
then $\mdimH(K^{\Z},D,\sigma)=\infty$.
\end{maincor}

Here and below, sums involving $1/b_m$ are taken over those $m$ with $b_m>0$, that is, with $2^{-m}\le\diam(K,d)$. The two conditions in Corollary~\ref{cor:E} are equivalent by Cauchy's condensation test, as $(b_m)$ is nondecreasing. We give two proofs of Corollary~\ref{cor:E} in Section~\ref{sec:E}. The first one is direct: it produces explicit measures on $K^{\Z}$ satisfying Frostman-type bounds for Bowen balls. The second one is a short application of Theorem~\ref{thm:A}: the summable sequence $(1/b_m)$ is used as the weights of a convex combination of uniform measures on maximal separated subsets of $K$ at the corresponding scales.

Finally, we determine exactly when the branching numbers of a countable alphabet determine the mean Hausdorff dimension of its full shift. By Corollaries~\ref{cor:D} and~\ref{cor:E}, they do so in two regimes: the mean Hausdorff dimension vanishes if the lower box dimension is finite, and it is infinite if $\sum_m1/b_m<\infty$. The following theorem shows that these are the only such regimes.

\begin{mainthm}\label{thm:F}
Let $(N_m)_{m\ge0}$ be a nondecreasing sequence of positive integers, put $b_m=\log N_m$, and assume that $b_m/m\to\infty$ and $\sum_{m:\,b_m>0}1/b_m=\infty$. Then there exist countable compact ultrametric spaces $(K_0,d_0)$ and $(K_\infty,d_\infty)$ such that
\[
\#(K_0,d_0,2^{-m})=\#(K_\infty,d_\infty,2^{-m})=N_m\qquad\text{for every }m\ge0,
\]
and
\[
\mdimH(K_0^{\Z},D_0,\sigma)=0\qquad\text{and}\qquad\mdimH(K_\infty^{\Z},D_\infty,\sigma)=\infty,
\]
where $D_0$ and $D_\infty$ are defined from $d_0$ and $d_\infty$ as in \eqref{eq:D}.
\end{mainthm}

In other words, the branching numbers of a countable compact metric space determine the mean Hausdorff dimension of its full shift if and only if its lower box dimension is finite or $\sum_m1/b_m<\infty$; in particular, Corollaries~\ref{cor:D} and~\ref{cor:E} cannot be improved. The two spaces in Theorem~\ref{thm:F} differ only in the arrangement of the points which appear at each scale; see Figure~\ref{fig:snowflakes}. The space $K_0$ consists of \emph{accumulated levels}: the $N_m-N_{m-1}$ points which appear at the scale $2^{-m}$ are at distance $2^{-m}$ from each other and from the accumulation point. The space $K_\infty$ is a mixture of levels and \emph{accumulated snowflakes}, finite trees which keep branching over long windows of scales. The snowflakes are responsible for the infinite mean Hausdorff dimension, since the uniform measure on a snowflake takes into account all the scales of that snowflake at once, while the levels only adjust the branching numbers. Both spaces are homeomorphic to $K_\ast$.

\subsection{Organization of the paper}
Section~\ref{sec:prelim} collects the precise definitions and some standard tools. In Section~\ref{sec:B} we prove Theorem~\ref{thm:B}. Section~\ref{sec:A} contains the proof of Theorem~\ref{thm:A}: the upper bound is deduced from Theorem~\ref{thm:B}, and the lower bound is based on the multiscale block Frostman lemma. In Section~\ref{sec:C} we prove Corollary~\ref{cor:C}(1), the inequalities of Remark~\ref{rem:box} and Corollary~\ref{cor:D}. Section~\ref{sec:E} contains the two proofs of Corollary~\ref{cor:E}, and Section~\ref{sec:sharp} the proof of Theorem~\ref{thm:F}, which in particular yields Corollary~\ref{cor:C}(2). All results remain valid for one-sided full shifts, see Remark~\ref{rem:one-sided}.

\section{Preliminaries}\label{sec:prelim}

\subsection{Notation and entropy}\label{subsec:entropy}

Throughout the paper, $\log$ denotes the logarithm in base $2$, and $0\log0=0$. For a finite or countable probability vector $\mathbf p=(p_i)_i$ we write $H(\mathbf p)=-\sum_ip_i\log p_i$, and for $t\in[0,1]$ we write $H(t)=H(t,1-t)$.

A \emph{topological dynamical system} (t.d.s.) is a triple $(X,d,T)$, where $(X,d)$ is a compact metric space and $T\colon X\to X$ is continuous. We denote by $\M(X)$ the space of Borel probability measures on $X$ with the weak$^*$ topology, and by $\M_T(X)\subset\M(X)$ the subset of $T$-invariant measures. For a Borel map $f$ between compact metric spaces and a Borel probability measure $\nu$ on its domain, $f_*\nu=\nu\circ f^{-1}$ denotes the push-forward of $\nu$ by $f$. For $N\ge1$, the \emph{Bowen metric} is $d_N(x,y)=\max_{0\le n<N}d(T^nx,T^ny)$.

A \emph{partition} always means a finite Borel partition, and the \emph{diameter} of a partition $\cP$ is $\diam(\cP,d)=\max_{P\in\cP}\diam(P,d)$. For partitions $\cP,\cQ$ of $X$ and $\mu\in\M(X)$ we write
\[
H_\mu(\cP)=-\sum_{P\in\cP}\mu(P)\log\mu(P),\qquad H_\mu(\cQ\mid\cP)=H_\mu(\cP\vee\cQ)-H_\mu(\cP),\qquad\cP_N=\bigvee_{n=0}^{N-1}T^{-n}\cP,
\]
and, for $\mu\in\M_T(X)$, we denote by $h_\mu(T,\cP)=\lim_{N\to\infty}\frac1NH_\mu(\cP_N)=\inf_{N\ge1}\frac1NH_\mu(\cP_N)$ the Kolmogorov--Sinai entropy of $\cP$. We shall use the following standard properties of entropy; see e.g.\ \cite[Chapter~4]{Wal82}.

\begin{lemma}\label{lem:entropy}
Let $Z$ be a compact metric space, let $\nu\in\M(Z)$, and let $\cP,\cQ,\cQ_1,\dots,\cQ_n$ be partitions of $Z$.
\begin{enumerate}[label=\textup{(\roman*)}]
\item $H_\nu(\cQ_1\vee\dots\vee\cQ_n)\le\sum_{j=1}^nH_\nu(\cQ_j)$, and $H_\nu(\cQ)\le\log|\cQ|$.
\item If $\nu=\sum_j\alpha_j\nu_j$ is a finite or countable convex combination of measures $\nu_j\in\M(Z)$, then $H_\nu(\cQ)\ge\sum_j\alpha_jH_{\nu_j}(\cQ)$.
\item $H_\nu(\cQ)\le H_\nu(\cP)+H_\nu(\cQ\mid\cP)$. If $S\colon Z\to Z$ is continuous and $\nu\in\M_S(Z)$, then $h_\nu(S,\cQ)\le H_\nu(\cQ)$ and $h_\nu(S,\cQ)\le h_\nu(S,\cP)+H_\nu(\cQ\mid\cP)$.
\item Let $\cQ=\{Q_1,\dots,Q_n\}$ and $\cP=\{P_1,\dots,P_n\}$ be partitions of $Z$, where empty atoms are allowed, and put $\beta=\sum_{i=1}^n\nu(P_i\setminus Q_i)$. Then $H_\nu(\cQ\mid\cP)\le\beta\log n+H(\beta)$.
\end{enumerate}
\end{lemma}

\begin{proof}
Items (i)--(iii) are standard; for (ii) one uses the concavity and continuity of $t\mapsto-t\log t$ on $[0,1]$. For (iv), let $E=\bigcup_{i}(P_i\cap Q_i)$ and $\cE=\{E,Z\setminus E\}$. Since $\cP$ is a partition, $Z\setminus E$ is the disjoint union of the sets $P_i\setminus Q_i$, so that $\nu(Z\setminus E)=\beta$ and $H_\nu(\cE)=H(\beta)$. By the standard properties of conditional entropy,
\[
H_\nu(\cQ\mid\cP)\le H_\nu(\cQ\vee\cE\mid\cP)=H_\nu(\cE\mid\cP)+H_\nu(\cQ\mid\cP\vee\cE)\le H(\beta)+H_\nu(\cQ\mid\cP\vee\cE).
\]
The partition $\cQ$ is trivial on each atom $P_i\cap E=P_i\cap Q_i$ of $\cP\vee\cE$, while each of the remaining atoms $P_i\setminus Q_i$, of total measure $\beta$, meets at most $n$ atoms of $\cQ$. Hence $H_\nu(\cQ\mid\cP\vee\cE)\le\beta\log n$.
\end{proof}

\subsection{Hausdorff dimension at a given scale}\label{subsec:hausdorff}

Following \cite{LT19}, for a compact metric space $(Y,\rho)$, $s\ge0$ and $\varepsilon>0$ we set
\[
\cH^s_\varepsilon(Y,\rho)=\inf\Big\{\sum_{n=1}^{\infty}\diam(E_n,\rho)^s:\ Y=\bigcup_{n\ge1}E_n,\ \diam(E_n,\rho)<\varepsilon\text{ for all }n\Big\},
\]
with the conventions $0^0=1$ and $\diam(\emptyset)^s=0$, and
\[
\dimH(Y,\rho,\varepsilon)=\sup\big\{s\ge0:\ \cH^s_\varepsilon(Y,\rho)\ge1\big\}.
\]
The function $\varepsilon\mapsto\dimH(Y,\rho,\varepsilon)$ is nonincreasing and converges to the Hausdorff dimension $\dimH(Y,\rho)$ as $\varepsilon\to0$. Lower bounds for $\dimH(Y,\rho,\varepsilon)$ are provided by the mass distribution principle.

\begin{lemma}[Mass distribution principle]\label{lem:mdp}
Let $(Y,\rho)$ be a compact metric space, let $\delta,t>0$, and let $\nu\in\M(Y)$ satisfy $\nu(E)\le\diam(E,\rho)^t$ for every Borel set $E\subset Y$ with $\diam(E,\rho)<\delta$. Then $\cH^t_\delta(Y,\rho)\ge1$, and in particular $\dimH(Y,\rho,\delta)\ge t$.
\end{lemma}

\begin{proof}
If $Y=\bigcup_nE_n$ with $\diam(E_n,\rho)<\delta$, then the closures $\overline{E_n}$ are Borel sets covering $Y$ with $\diam(\overline{E_n},\rho)=\diam(E_n,\rho)$, so $1\le\sum_n\nu(\overline{E_n})\le\sum_n\diam(E_n,\rho)^t$.
\end{proof}

Conversely, we shall use the following Frostman-type lemma from \cite{LT19}, which is a consequence of Howroyd's version \cite{How95} of Frostman's lemma for compact metric spaces.

\begin{lemma}[{\cite[Corollary~4.4]{LT19}}]\label{lem:frostman}
For every $0<c<1$ there exists $\delta_0=\delta_0(c)\in(0,1)$ with the following property. Let $(Z,\rho)$ be a compact metric space, let $0<\delta<\delta_0$, and let $t>0$ satisfy $t<c\cdot\dimH(Z,\rho,\delta)$. Then there exists $\nu\in\M(Z)$ such that
\[
\nu(E)\le\diam(E,\rho)^t\qquad\text{for every Borel set }E\subset Z\text{ with }\diam(E,\rho)<\delta/6.
\]
\end{lemma}

In \cite[Corollary~4.4]{LT19} the conclusion is stated with the exponent $c\cdot\dimH(Z,\rho,\delta)$ in place of $t$; since $\diam(E,\rho)<\delta/6<1$ and $t<c\cdot\dimH(Z,\rho,\delta)$, this implies the form above.

\subsection{Mean Hausdorff dimension}\label{subsec:mdimH}

The \emph{upper} and \emph{lower mean Hausdorff dimensions} \cite{LT19} of a t.d.s.\ $(X,d,T)$ are
\begin{align*}
\umdimH(X,d,T)&=\lim_{\varepsilon\to0}\limsup_{N\to\infty}\frac{\dimH(X,d_N,\varepsilon)}{N},\\
\lmdimH(X,d,T)&=\lim_{\varepsilon\to0}\liminf_{N\to\infty}\frac{\dimH(X,d_N,\varepsilon)}{N};
\end{align*}
the limits in $\varepsilon$ exist by monotonicity. If they coincide, the common value is the \emph{mean Hausdorff dimension} $\mdimH(X,d,T)$.

\subsection{R\'enyi information dimension}\label{subsec:rid}

Let $(K,d)$ be a compact metric space and $\mu\in\M(K)$. For $\varepsilon>0$ let
\[
H_\mu(\varepsilon)=\inf\big\{H_\mu(\cQ):\ \cQ\text{ is a partition of }K\text{ with }\diam(\cQ,d)\le\varepsilon\big\}.
\]
The \emph{lower R\'enyi information dimension} of $\mu$ \cite{Ren59} is
\[
\rid(K,d,\mu)=\liminf_{\varepsilon\to0}\frac{H_\mu(\varepsilon)}{\log(1/\varepsilon)}.
\]
We write $\rid(\mu)$ when the metric space is clear from the context. It is often convenient to work with dyadic scales: for an integer $r\ge0$ we write
\[
I_r(\mu)=H_\mu(2^{-r}).
\]
The sequence $(I_r(\mu))_r$ is nondecreasing, and
\begin{equation}\label{eq:rid-dyadic}
\rid(K,d,\mu)=\liminf_{r\to\infty}\frac{I_r(\mu)}{r}.
\end{equation}
Indeed, if $2^{-r-1}<\varepsilon\le2^{-r}$, then $H_\mu(\varepsilon)\ge I_r(\mu)$ and $\log(1/\varepsilon)<r+1$, which gives the inequality ``$\ge$'' in \eqref{eq:rid-dyadic}; the converse inequality is clear.

The dynamical counterpart is defined following \cite{GS21}. For a t.d.s.\ $(X,d,T)$, $\mu\in\M_T(X)$ and $\varepsilon>0$ let
\[
h_\mu(T,\varepsilon)=\inf\big\{h_\mu(T,\cP):\ \cP\text{ is a partition of }X\text{ with }\diam(\cP,d)\le\varepsilon\big\},
\]
and define the \emph{lower mean R\'enyi information dimension} of $\mu$ by
\[
\mrid(X,d,T,\mu)=\liminf_{\varepsilon\to0}\frac{h_\mu(T,\varepsilon)}{\log(1/\varepsilon)}.
\]

\subsection{Box dimension}\label{subsec:box}

A set $E\subset K$ is \emph{$\varepsilon$-separated} if $d(x,y)\ge\varepsilon$ for all distinct $x,y\in E$. We denote by $\#(K,d,\varepsilon)$ the maximal cardinality of an $\varepsilon$-separated subset of $K$, which is finite by compactness. For $m\ge0$, the \emph{$m$-th branching number} of $(K,d)$ is
\[
b_m=\log\#(K,d,2^{-m}).
\]
The sequence $(b_m)$ is nondecreasing, and $b_m>0$ if and only if $2^{-m}\le\diam(K,d)$. The \emph{lower} and \emph{upper box dimensions} of $(K,d)$ are
\begin{align*}
\ldimB(K,d)&=\liminf_{\varepsilon\to0}\frac{\log\#(K,d,\varepsilon)}{\log(1/\varepsilon)}=\liminf_{m\to\infty}\frac{b_m}{m},\\
\udimB(K,d)&=\limsup_{\varepsilon\to0}\frac{\log\#(K,d,\varepsilon)}{\log(1/\varepsilon)}=\limsup_{m\to\infty}\frac{b_m}{m},
\end{align*}
and $\dimB(K,d)$ denotes their common value when they agree.

\subsection{Full shifts}\label{subsec:fullshift}

For a compact metric space $(K,d)$, the full shift $(K^{\Z},D,\sigma)$ is defined as in the introduction, with $D$ as in \eqref{eq:D}. We write $\pi_i\colon K^{\Z}\to K$, $\pi_i(x)=x_i$, for the coordinate projections, and $D_N$ for the Bowen metric of $D$ with respect to $\sigma$.

\section{A general upper bound: proof of Theorem~\ref{thm:B}}\label{sec:B}

Throughout this section, $(X,d,T)$ is a topological dynamical system. The invariant measure in our proof of Theorem~\ref{thm:B} is constructed in the same way as the measures used by Lindenstrauss and Tsukamoto in their proof of \eqref{eq:LT}: it is a weak$^*$ limit of orbit averages of Frostman measures, the only difference being that we apply Frostman's lemma to the Bowen metrics $d_N$ rather than to the metrics $\bar d_N$. What changes is the way in which the dimension of this measure is estimated: instead of the rate distortion function, we bound from below the entropies of partitions of small diameter, by means of Misiurewicz's block counting argument (Lemma~\ref{lem:misiurewicz}) combined with a regularization of partitions (Lemma~\ref{lem:regular}).

\subsection{Two lemmas}

The following two results are standard (see \cite{Wal82}). The first one is the block counting argument from Misiurewicz's proof of the variational principle for entropy \cite{Mis76}. It converts lower bounds for Shannon entropies of long blocks into a lower bound for a Kolmogorov--Sinai entropy.

\begin{lemma}\label{lem:misiurewicz}
Let $N_k\to\infty$, let $\nu_k\in\M(X)$, and put $\mu_k=\frac1{N_k}\sum_{n=0}^{N_k-1}T^n_*\nu_k$. Suppose that $\mu_k\to\mu$ in the weak$^*$ topology. Then $\mu\in\M_T(X)$, and for every partition $\cP$ of $X$ such that $\mu(\partial P)=0$ for all $P\in\cP$, we have
\[
\limsup_{k\to\infty}\frac{1}{N_k}H_{\nu_k}(\cP_{N_k})\le h_\mu(T,\cP).
\]
\end{lemma}

Lemma~\ref{lem:misiurewicz} requires partitions with $\mu$-null boundaries. The next lemma removes this restriction at a negligible cost.

\begin{lemma}[Regularization]\label{lem:regular}
Let $(Z,\rho)$ be a compact metric space, let $\mu\in\M(Z)$, let $r>0$, let $\cP$ be a partition of $Z$ with $\diam(\cP,\rho)\le r$, and let $\eta>0$. Then there exists a partition $\cQ$ of $Z$ such that
\[
\diam(\cQ,\rho)\le2r,\qquad\mu(\partial Q)=0\ \text{ for all }Q\in\cQ,\qquad H_\mu(\cQ\mid\cP)\le\eta.
\]
In particular, if $S\colon Z\to Z$ is continuous and $\mu\in\M_S(Z)$, then $h_\mu(S,\cQ)\le h_\mu(S,\cP)+\eta$.
\end{lemma}

\subsection{Proof of Theorem~\ref{thm:B}}

We may assume that $\umdimH(X,d,T)>0$. Fix $0<s<\umdimH(X,d,T)$. We shall construct $\mu\in\M_T(X)$ with $\mrid(X,d,T,\mu)\ge s$; as $s$ is arbitrary, this proves the theorem.

\emph{Step 1: Frostman measures.} Choose $0<c<1$ with $c\cdot\umdimH(X,d,T)>s$, and let $\delta_0=\delta_0(c)$ be given by Lemma~\ref{lem:frostman}. Since $\varepsilon\mapsto\limsup_{N}\frac1N\dimH(X,d_N,\varepsilon)$ is nonincreasing and converges to $\umdimH(X,d,T)$ as $\varepsilon\to0$, there exists $0<\delta<\delta_0$ with $\limsup_N\frac1N\dimH(X,d_N,\delta)>s/c$. Choose $N_1<N_2<\cdots$ with $c\cdot\dimH(X,d_{N_k},\delta)>sN_k$. Lemma~\ref{lem:frostman}, applied to $(X,d_{N_k})$ with $t=sN_k$, provides $\nu_k\in\M(X)$ such that
\begin{equation}\label{eq:B-frostman}
\nu_k(E)\le\diam(E,d_{N_k})^{sN_k}\qquad\text{whenever }\diam(E,d_{N_k})<\delta/6.
\end{equation}
Put $\mu_k=\frac1{N_k}\sum_{n=0}^{N_k-1}T^n_*\nu_k$. Passing to a subsequence, we may assume that $\mu_k\to\mu$ in the weak$^*$ topology; then $\mu\in\M_T(X)$ by Lemma~\ref{lem:misiurewicz}. We show that $\mrid(X,d,T,\mu)\ge s$.

\emph{Step 2: partitions with null boundaries.} Let $0<r<\delta/6$ and let $\cQ$ be a partition of $X$ with $\diam(\cQ,d)\le r$ and $\mu(\partial Q)=0$ for all $Q\in\cQ$. If $x,y$ lie in a common atom of $\cQ_N$, then $T^nx,T^ny$ lie in a common atom of $\cQ$ for every $0\le n<N$; hence $\diam(\cQ_N,d_N)\le r$. By \eqref{eq:B-frostman}, every atom $C$ of $\cQ_{N_k}$ satisfies $\nu_k(C)\le r^{sN_k}$, and therefore
\[
\frac1{N_k}H_{\nu_k}(\cQ_{N_k})=\frac1{N_k}\sum_C\nu_k(C)\log\frac1{\nu_k(C)}\ge s\log\frac1r\qquad\text{for every }k.
\]
By Lemma~\ref{lem:misiurewicz},
\begin{equation}\label{eq:B-null}
s\log\frac1r\le h_\mu(T,\cQ)\qquad\text{for all }0<r<\delta/6\text{ and all such }\cQ.
\end{equation}

\emph{Step 3: general partitions.} Let $0<\varrho<\delta/12$, let $\cP$ be an arbitrary partition of $X$ with $\diam(\cP,d)\le\varrho$, and let $\eta>0$. Lemma~\ref{lem:regular} provides a partition $\cQ$ with $\diam(\cQ,d)\le2\varrho<\delta/6$, $\mu$-null boundaries and $h_\mu(T,\cQ)\le h_\mu(T,\cP)+\eta$. Combined with \eqref{eq:B-null} for $r=2\varrho$, this gives
\[
h_\mu(T,\cP)\ge s\log\frac1{2\varrho}-\eta.
\]
Letting $\eta\to0$ and taking the infimum over $\cP$, we get $h_\mu(T,\varrho)\ge s\log\frac{1}{2\varrho}$ for all $0<\varrho<\delta/12$, and therefore $\mrid(X,d,T,\mu)\ge s$. \qed

\section{The formula for full shifts: proof of Theorem~\ref{thm:A}}\label{sec:A}

Throughout this section $(K,d)$ is a compact metric space and $X=K^{\Z}$, equipped with the metric $D$ from \eqref{eq:D} and the shift $\sigma$.

\subsection{The upper bound}

For a partition $\cQ$ of $K$ and $M\ge0$ put
\[
\cQ^{(M)}=\bigvee_{|j|\le M}\pi_j^{-1}\cQ,
\]
a partition of $X$ into cylinder sets.

\begin{lemma}\label{lem:window-diam}
Let $r>0$, let $\cQ$ be a partition of $K$ with $\diam(\cQ,d)\le r$, and let $M\ge0$ satisfy $2^{1-M}\diam(K,d)\le r$. Then $\diam(\cQ^{(M)},D)\le4r$.
\end{lemma}

\begin{proof}
If $x,y$ lie in a common atom of $\cQ^{(M)}$, then $d(x_j,y_j)\le r$ for $|j|\le M$, and so
\[
D(x,y)\le r\sum_{|j|\le M}2^{-|j|}+\diam(K,d)\sum_{|j|>M}2^{-|j|}\le3r+2^{1-M}\diam(K,d)\le4r.\qedhere
\]
\end{proof}

\begin{lemma}\label{lem:window-entropy}
For every $\nu\in\M_\sigma(X)$, every partition $\cQ$ of $K$ and every $M\ge0$ we have $h_\nu(\sigma,\cQ^{(M)})=h_\nu(\sigma,\pi_0^{-1}\cQ)$.
\end{lemma}

\begin{proof}
Put $\cR=\pi_0^{-1}\cQ$. Since $\pi_j=\pi_0\circ\sigma^j$, we have $\pi_j^{-1}\cQ=\sigma^{-j}\cR$, and so
\[
\bigvee_{n=0}^{N-1}\sigma^{-n}\cQ^{(M)}=\bigvee_{j=-M}^{N-1+M}\sigma^{-j}\cR=\sigma^{M}\Big(\bigvee_{i=0}^{N+2M-1}\sigma^{-i}\cR\Big).
\]
Here $\sigma^M\cP=\{\sigma^M(P):\ P\in\cP\}$ for a partition $\cP$. As $\nu$ is $\sigma$-invariant, the $\nu$-entropy of this partition equals $H_\nu(\cR_{N+2M})$. Dividing by $N$ and letting $N\to\infty$, we obtain $h_\nu(\sigma,\cQ^{(M)})=\lim_N\frac{N+2M}{N}\cdot\frac{1}{N+2M}H_\nu(\cR_{N+2M})=h_\nu(\sigma,\cR)$.
\end{proof}

\begin{proposition}\label{prop:mrid-rid}
For every $\nu\in\M_\sigma(X)$,
\[
\mrid(X,D,\sigma,\nu)\le\rid(K,d,(\pi_0)_*\nu).
\]
\end{proposition}

\begin{proof}
Let $\mu=(\pi_0)_*\nu$. Fix $0<r<1/4$, let $\cQ$ be a partition of $K$ with $\diam(\cQ,d)\le r$, and choose $M$ with $2^{1-M}\diam(K,d)\le r$. By Lemma~\ref{lem:window-diam}, $\cQ^{(M)}$ is admissible in the definition of $h_\nu(\sigma,4r)$, so by Lemma~\ref{lem:window-entropy} and Lemma~\ref{lem:entropy}(iii),
\[
h_\nu(\sigma,4r)\le h_\nu(\sigma,\cQ^{(M)})=h_\nu(\sigma,\pi_0^{-1}\cQ)\le H_\nu(\pi_0^{-1}\cQ)=H_\mu(\cQ).
\]
Taking the infimum over $\cQ$ gives $h_\nu(\sigma,4r)\le H_\mu(r)$. Hence
\[
\mrid(X,D,\sigma,\nu)=\liminf_{r\to0}\frac{h_\nu(\sigma,4r)}{\log(1/(4r))}\le\liminf_{r\to0}\frac{H_\mu(r)}{\log(1/r)}\cdot\frac{\log(1/r)}{\log(1/r)-2}=\rid(K,d,\mu).\qedhere
\]
\end{proof}

\begin{proof}[Proof of the upper bound in Theorem~\ref{thm:A}]
By Theorem~\ref{thm:B} and Proposition~\ref{prop:mrid-rid},
\begin{align*}
\umdimH(X,D,\sigma)&\le\sup_{\nu\in\M_\sigma(X)}\mrid(X,D,\sigma,\nu)\\
&\le\sup_{\nu\in\M_\sigma(X)}\rid(K,d,(\pi_0)_*\nu)\le\sup_{\mu\in\M(K)}\rid(K,d,\mu).\qedhere
\end{align*}
\end{proof}

\subsection{Finite models}

Recall from Section~\ref{subsec:rid} that $I_r(\mu)=H_\mu(2^{-r})$ denotes the entropy of $\mu\in\M(K)$ at the dyadic scale $2^{-r}$. Let now $F\subset K$ be a nonempty finite set. We identify probability measures on $F$ with probability vectors $p=(p_x)_{x\in F}$, and say that $p$ has \emph{full support} if $p_x>0$ for all $x\in F$. For an integer $r\ge0$ let $I^F_r(p)$ be the minimum of $H_p(\cQ)$ over all partitions $\cQ$ of $F$ into sets of $d$-diameter at most $2^{-r}$; that is, $I^F_r(p)$ is the entropy of $p$ at scale $2^{-r}$ computed in the metric space $(F,d)$. Moreover, let
\begin{align*}
\cA_r(F)&=\big\{A\subset F:\ A\ne\emptyset,\ \diam(A,d)\le2^{-r}\big\},\\
\cC_r(F)&=\conv\{\one_A:\ A\in\cA_r(F)\}\subset[0,1]^F,
\end{align*}
and, for $p$ with full support,
\[
\Phi_r(p)=\min_{a\in\cC_r(F)}\sum_{x\in F}p_x\log\frac1{a_x}.
\]

It may help the reader to think of these objects in terms of coding. To describe a point $x\in F$ with precision $2^{-r}$, it suffices to describe a cell $A\in\cA_r(F)$ containing it. If the cells form a partition $\cQ$ of $F$ and the cell $Q$ containing $x$ is described with $\log(1/p(Q))$ bits, as in Shannon's code, the average cost is $H_p(\cQ)$; thus $I^F_r(p)$ is the least average number of bits needed to describe a $p$-random point with precision $2^{-r}$. A vector $a=\sum_A\vartheta_A\one_A\in\cC_r(F)$ is a more flexible way of assigning codelengths, in which overlapping cells are allowed: $a_x$ collects the weights of all the cells containing $x$, and $\log(1/a_x)$ is the codelength of $x$. For a partition $\cQ$ and $\vartheta_Q=p(Q)$ one recovers the previous code. In this sense $\cC_r(F)$ is the collection of admissible codes, which plays the role of the Kraft inequality, and $\Phi_r(p)$ is the least average codelength of an admissible code. As partitions give admissible codes, $\Phi_r(p)\le I^F_r(p)$, and Lemma~\ref{lem:duality}(b) is an analogue of Shannon's source coding theorem: allowing overlapping cells shortens the average codelength by at most a logarithmic term.

\begin{lemma}\label{lem:duality}
Let $F\subset K$ be a nonempty finite set, let $r\ge0$, and let $p$ be a probability vector on $F$ with full support.
\begin{enumerate}[label=\textup{(\alph*)}]
\item The minimum defining $\Phi_r(p)$ is attained, and every minimizer has positive coordinates.
\item $\Phi_r(p)\le I^F_r(p)\le\Phi_r(p)+\log\big(\Phi_r(p)+1\big)+4$.
\item $\Phi_r$ is nonnegative and concave on the set of full-support probability vectors on $F$.
\item For every $0<\alpha<1$ there exists $R_\alpha<\infty$, depending only on $\alpha$, such that $I^F_r(p)\ge R_\alpha$ implies $\Phi_r(p)\ge\alpha\, I^F_r(p)$.
\end{enumerate}
\end{lemma}

\begin{proof}
(a) The set $\cC_r(F)$ is compact, and $a_x\le1$ for all $a\in\cC_r(F)$ and $x\in F$. It contains $|F|^{-1}\one_F$, the average of the indicators of the singletons (which belong to $\cA_r(F)$). The function $a\mapsto\sum_xp_x\log(1/a_x)$ is lower semicontinuous with values in $[0,\infty]$ and finite at $|F|^{-1}\one_F$, so its minimum is attained; as $p$ has full support, every minimizer has positive coordinates.

(b) Let $\cQ=\{A_1,\dots,A_n\}$ be a partition of $F$ into sets of diameter at most $2^{-r}$. Then $a=\sum_ip(A_i)\one_{A_i}\in\cC_r(F)$ and $a_x=p(A_i)$ for $x\in A_i$, so that $\sum_xp_x\log(1/a_x)=H_p(\cQ)$. This proves $\Phi_r(p)\le I^F_r(p)$.

For the second inequality, let $a$ be a minimizer and write $a=\sum_{A\in\cA_r(F)}\vartheta_A\one_A$ with $\vartheta_A\ge0$ and $\sum_A\vartheta_A=1$. Put $t_x=\log(1/a_x)\in[0,\infty)$ and, for integers $k\ge0$, $F_k=\{x\in F:\ k\le t_x<k+1\}$. Fix $k$ with $F_k\ne\emptyset$. If $R\subset F_k$ is nonempty, then, as $a_x>2^{-(k+1)}$ for $x\in F_k$,
\[
\sum_{A}\vartheta_A\,p(A\cap R)=\sum_{x\in R}p_xa_x>2^{-(k+1)}p(R),
\]
so there is $A\in\cA_r(F)$ with $p(A\cap R)>2^{-(k+1)}p(R)$. Starting from $R_0=F_k$, choose inductively $A_n\in\cA_r(F)$ with $p(A_n\cap R_{n-1})>2^{-(k+1)}p(R_{n-1})$ and put $Q_n=A_n\cap R_{n-1}$, $R_n=R_{n-1}\setminus Q_n$, as long as $R_{n-1}\ne\emptyset$. Since $p$ has full support, every $Q_n$ is nonempty, so the procedure stops after finitely many steps and produces a partition $\cQ_k=\{Q_1,\dots,Q_L\}$ of $F_k$ into sets of diameter at most $2^{-r}$, with $\tau_n:=p(Q_n)/p(R_{n-1})\ge2^{-(k+1)}$. Let $p_k=p(\,\cdot\mid F_k)$. By the grouping property of entropy,
\[
H_{p_k}(\cQ_k)=\sum_{n=1}^L\frac{p(R_{n-1})}{p(F_k)}H(\tau_n).
\]
Since $(1-\tau)\log\frac1{1-\tau}\le\tau\log e$ for $\tau\in[0,1]$, we have $H(\tau_n)\le\tau_n\big(\log\frac1{\tau_n}+\log e\big)\le\tau_n(k+1+\log e)$, and hence
\[
H_{p_k}(\cQ_k)\le(k+1+\log e)\sum_{n=1}^L\frac{p(Q_n)}{p(F_k)}=k+1+\log e.
\]
Let $\cQ=\bigcup_k\cQ_k$, which is a partition of $F$ into sets of diameter at most $2^{-r}$, and put $\omega_k=p(F_k)$. As $\cQ$ refines $\{F_k\}_k$,
\[
I^F_r(p)\le H_p(\cQ)=H(\omega)+\sum_k\omega_kH_{p_k}(\cQ_k)\le H(\omega)+\bar k+1+\log e,
\]
where $\bar k=\sum_k\omega_kk\le\sum_xp_xt_x=\Phi_r(p)$. Finally, a probability vector $\omega$ on $\{0,1,2,\dots\}$ with mean $\bar k$ satisfies $H(\omega)\le\log(\bar k+1)+\log e$. This is clear if $\bar k=0$; otherwise, with $\theta=\bar k/(\bar k+1)$, the concavity of the logarithm gives
\[
H(\omega)+\log(1-\theta)+\bar k\log\theta=\sum_{k:\,\omega_k>0}\omega_k\log\frac{(1-\theta)\theta^k}{\omega_k}\le\log\sum_{k\ge0}(1-\theta)\theta^k=0,
\]
so that $H(\omega)\le\log(\bar k+1)+\bar k\log(1+1/\bar k)\le\log(\bar k+1)+\log e$. Altogether, $I^F_r(p)\le\Phi_r(p)+\log(\Phi_r(p)+1)+1+2\log e$, and (b) follows since $1+2\log e<4$.

(c) Nonnegativity follows from $a_x\le1$. By (a), $\Phi_r$ is the pointwise minimum of the linear functions $p\mapsto\sum_xp_x\log(1/a_x)$ over those $a\in\cC_r(F)$ with positive coordinates, hence it is concave.

(d) By (b) and the monotonicity of the logarithm, $\Phi_r(p)\ge I^F_r(p)-\log(I^F_r(p)+1)-4$, and the right-hand side is at least $\alpha I^F_r(p)$ once $I^F_r(p)$ is larger than a constant depending only on $\alpha$.
\end{proof}

The next lemma produces, for a given finitely supported measure $p^0$, a perturbation $p$ of $p^0$ together with a family of ``tilted'' measures $q_j$ adapted to the scales $2^{-r_j}$.

\begin{lemma}\label{lem:tilt}
Let $F\subset K$ be a nonempty finite set, let $p^0$ be a probability vector on $F$ with full support, let $r_1,\dots,r_J\ge0$ be integers, let $0<\delta<1$, and let $w_1,\dots,w_J>0$ satisfy $\sum_jw_j=1$. Then there exist full-support probability vectors $p,q_1,\dots,q_J$ on $F$ and numbers $c_1,\dots,c_J\ge0$ such that, for every $1\le j\le J$, writing $B_j=\log\frac{1}{\delta w_j}$,
\begin{enumerate}[label=\textup{(\alph*)}]
\item $\Phi_{r_j}(p)\ge(1-\delta)\Phi_{r_j}(p^0)$;
\item $q_j(A)\le2^{-c_j}$ for every $A\in\cA_{r_j}(F)$, and $c_j\ge\Phi_{r_j}(p)$;
\item $-B_j\le\log\frac{p_x}{q_{j,x}}\le c_j$ for every $x\in F$.
\end{enumerate}
Moreover, the function $U_j(x)=c_j-\log\frac{p_x}{q_{j,x}}$ satisfies
\[
\sum_{x\in F}p_xU_j(x)=\Phi_{r_j}(p)\qquad\text{and}\qquad\sum_{x\in F}p_x2^{U_j(x)}=2^{c_j}.
\]
\end{lemma}

\begin{proof}
Let $\Delta=\{u:\ u\text{ is a probability vector on }F\text{ with }u_x\ge(1-\delta)p^0_x\text{ for all }x\in F\}$. This is a nonempty compact convex set of full-support vectors. Fix $1\le j\le J$. For $u\in\Delta$, by Lemma~\ref{lem:duality}(a) the minimum defining $\Phi_{r_j}(u)$ is attained at some $b=b^{(j)}(u)\in\cC_{r_j}(F)$ with positive coordinates, and the minimizer is unique, since $b\mapsto\sum_xu_x\log(1/b_x)$ is strictly convex on $(0,1]^F$. Comparing with $|F|^{-1}\one_F\in\cC_{r_j}(F)$ gives $u_x\log(1/b^{(j)}_x(u))\le\log|F|$, hence $b^{(j)}_x(u)\ge2^{-\log|F|/((1-\delta)p^0_x)}$ for all $u\in\Delta$ and $x\in F$. Thus the minimizers stay in a compact subset of $(0,1]^F$, and the map $u\mapsto b^{(j)}(u)$ is continuous on $\Delta$: if $u_n\to u$ in $\Delta$ and $b^{(j)}(u_{n_i})\to b$ along a subsequence, then passing to the limit in the inequalities $\sum_x(u_{n_i})_x\log(1/b^{(j)}_x(u_{n_i}))\le\sum_x(u_{n_i})_x\log(1/a_x)$, $a\in\cC_{r_j}(F)$, shows that $b$ is a minimizer for $u$, whence $b=b^{(j)}(u)$ by uniqueness.

Let $A\in\cA_{r_j}(F)$. For $t\in[0,1]$, the vector $b_t=(1-t)b^{(j)}(u)+t\one_A$ belongs to $\cC_{r_j}(F)$, so the right derivative at $t=0$ of $t\mapsto\sum_xu_x\log(1/(b_t)_x)$ is nonnegative. This derivative equals $\frac1{\ln2}\big(1-\sum_{x\in A}u_x/b^{(j)}_x(u)\big)$, and therefore
\begin{equation}\label{eq:first-order}
\sum_{x\in A}\frac{u_x}{b^{(j)}_x(u)}\le1\qquad\text{for every }A\in\cA_{r_j}(F).
\end{equation}
Define
\[
Y_j(u)=\sum_{x\in F}\frac{u_x}{b^{(j)}_x(u)},\qquad q_j(u)_x=\frac{u_x}{b^{(j)}_x(u)\,Y_j(u)},\qquad c_j(u)=\log Y_j(u).
\]
Since $b^{(j)}_x(u)\le1$, we have $Y_j(u)\ge1$ and $c_j(u)\ge0$; moreover $q_j(u)$ is a full-support probability vector depending continuously on $u$. By \eqref{eq:first-order}, $q_j(u)(A)\le1/Y_j(u)=2^{-c_j(u)}$ for every $A\in\cA_{r_j}(F)$, and by the concavity of the logarithm,
\[
c_j(u)=\log\sum_xu_x\frac{1}{b^{(j)}_x(u)}\ge\sum_xu_x\log\frac1{b^{(j)}_x(u)}=\Phi_{r_j}(u).
\]
The map $\Psi(u)=(1-\delta)p^0+\delta\sum_{j=1}^Jw_jq_j(u)$ is continuous and maps $\Delta$ into $\Delta$. By Brouwer's fixed point theorem there exists $p\in\Delta$ with $\Psi(p)=p$. Put $q_j=q_j(p)$ and $c_j=c_j(p)$; then (b) holds by the above. By Lemma~\ref{lem:duality}(c),
\[
\Phi_{r_j}(p)\ge(1-\delta)\Phi_{r_j}(p^0)+\delta\,\Phi_{r_j}\Big(\sum_{\ell}w_\ell q_\ell\Big)\ge(1-\delta)\Phi_{r_j}(p^0),
\]
which is (a). The fixed point identity gives $p_x\ge\delta w_jq_{j,x}$, i.e.\ $\log(p_x/q_{j,x})\ge-B_j$, while $p_x/q_{j,x}=b^{(j)}_x(p)Y_j(p)\le Y_j(p)=2^{c_j}$; this proves (c). Finally, $U_j(x)=c_j-\log(p_x/q_{j,x})=\log(1/b^{(j)}_x(p))$, so $\sum_xp_xU_j(x)=\Phi_{r_j}(p)$ and $\sum_xp_x2^{U_j(x)}=Y_j(p)=2^{c_j}$.
\end{proof}

In the coding language introduced before Lemma~\ref{lem:duality}, $U_j(x)=\log(1/b^{(j)}_x(p))$ is the length of $x$ in an optimal admissible code at scale $2^{-r_j}$, and its average is $\Phi_{r_j}(p)$. The measure $q_j$ is obtained from $p$ by multiplying the weight of every point $x$ by $2^{U_j(x)}$ and normalizing, that is, by favouring the points which are expensive to describe. The optimality of the code, in the form \eqref{eq:first-order}, says precisely that after this reweighting every cell has mass at most $2^{-c_j}$, where $c_j\ge\Phi_{r_j}(p)$: the measure $q_j$ is spread out at scale $2^{-r_j}$, as in Frostman's lemma. In the proof of Proposition~\ref{prop:block-frostman} this property is transferred from $q_j$ to $p$ on long blocks: the ratio between $p^{\otimes N}$ and $q_j^{\otimes N}$ at a block $(x_0,\dots,x_{N-1})$ equals $2^{Nc_j-\sum_iU_j(x_i)}$, and by the law of large numbers the total codelength $\sum_iU_j(x_i)$ is close to its average $N\Phi_{r_j}(p)$ for most blocks. To make this quantitative, the codelengths have to be bounded, i.e.\ no point should be much more expensive to describe than the average, and this has to hold at all scales simultaneously. This is the role of the fixed point: the identity $p=(1-\delta)p^0+\delta\sum_jw_jq_j$ means that $p$ gives every point at least a fraction $\delta w_j$ of the weight that $q_j$ gives it, which forces $U_j\le c_j+B_j$. As $q_j$ depends on $p$, this is a fixed point problem, and the concavity of $\Phi_{r_j}$ ensures that replacing $p^0$ by $p$ does not decrease the average codelengths by much.

The large deviation estimate we need is the following standard form of Hoeffding's inequality \cite{Hoe63}.

\begin{lemma}[Hoeffding's inequality]\label{lem:hoeffding}
Let $Y_1,\dots,Y_N$ be independent random variables with $0\le Y_i\le L$ almost surely and $\mathbb{E}Y_i=g$ for all $i$. Then for every $\eta>0$,
\[
\mathbb{P}\Big\{\frac1N\sum_{i=1}^NY_i\le g-\eta\Big\}\le\exp\Big(-\frac{2N\eta^2}{L^2}\Big).
\]
\end{lemma}

The last ingredient replaces an arbitrary measure on $K$ by a finitely supported one, at the cost of one dyadic scale.

\begin{lemma}[Discretization]\label{lem:discretize}
Let $\lambda\in\M(K)$ and let $R\ge1$ be an integer. There exist a nonempty finite set $F\subset K$ and a full-support probability vector $p^0$ on $F$ such that
\[
I^F_r(p^0)\ge I_{r-1}(\lambda)\qquad\text{for every }1\le r\le R.
\]
\end{lemma}

\begin{proof}
By compactness, there is a partition $\cP=\{P_1,\dots,P_M\}$ of $K$ with $\diam(\cP,d)\le2^{-(R+1)}$. Choose points $z_i\in P_i$ for those $i$ with $\lambda(P_i)>0$, and put
\[
p^0=\sum_{i:\,\lambda(P_i)>0}\lambda(P_i)\,\delta_{z_i},\qquad F=\{z_i:\ \lambda(P_i)>0\}.
\]
Then $p^0$ has full support on $F$. Let $1\le r\le R$ and let $\cQ$ be a partition of $F$ into sets of diameter at most $2^{-r}$. For $A\in\cQ$ let $A^\ast=\bigcup\{P_i:\ z_i\in A\}$, and let $\cQ^\ast=\{A^\ast:\ A\in\cQ\}\cup\{P_i:\ \lambda(P_i)=0\}$, a partition of $K$. If $x\in P_i$ and $y\in P_{i'}$ with $z_i,z_{i'}\in A$, then
\[
d(x,y)\le d(x,z_i)+d(z_i,z_{i'})+d(z_{i'},y)\le2^{-(R+1)}+2^{-r}+2^{-(R+1)}\le2^{-(r-1)},
\]
since $r\le R$; the remaining atoms of $\cQ^\ast$ have diameter at most $2^{-(R+1)}$. Thus $\diam(\cQ^\ast,d)\le2^{-(r-1)}$. Moreover $\lambda(A^\ast)=\sum_{i:\,z_i\in A}\lambda(P_i)=p^0(A)$, while the atoms $P_i$ with $\lambda(P_i)=0$ do not contribute to the entropy. Hence $H_{p^0}(\cQ)=H_\lambda(\cQ^\ast)\ge I_{r-1}(\lambda)$, and taking the minimum over $\cQ$ proves the lemma.
\end{proof}

\subsection{A multiscale block Frostman lemma}

We now state and prove the main technical result of the paper. For a finite set $F$ and $N\ge1$ we denote by $\pi_i\colon F^N\to F$, $0\le i<N$, the coordinate projections.

\begin{proposition}[Multiscale block Frostman lemma]\label{prop:block-frostman}
For every $\varepsilon\in(0,1/4)$ there exist constants $H_0=H_0(\varepsilon)\ge2$ and $\gamma=\gamma(\varepsilon)>0$ with the following property. Let $\lambda\in\M(K)$, let $N,J\ge1$, let $r_1,\dots,r_J\ge1$ be integers and let $w_1,\dots,w_J>0$ satisfy $\sum_jw_j=1$. Assume that
\[
I_{r_j-1}(\lambda)\ge H_0\quad\text{for }1\le j\le J,\qquad\text{and}\qquad\sum_{j=1}^J\exp(-\gamma Nw_j^2)\le\frac12.
\]
Then there exist a nonempty finite set $F\subset K$, a probability measure $\Theta$ on $F^N$, and full-support probability measures $\zeta_1,\dots,\zeta_J$ on $F$ such that for every $1\le j\le J$:
\begin{enumerate}[label=\textup{(\roman*)}]
\item if $B\subset F^N$ satisfies $\diam(\pi_i(B),d)\le2^{-r_j}$ for all $0\le i<N$, then
\[
\Theta(B)\le2^{1-(1-\varepsilon)^3N\,I_{r_j-1}(\lambda)};
\]
\item if $A\subset F$ satisfies $\diam(A,d)\le2^{-r_j}$, then
\[
\zeta_j(A)\le2^{-(1-\varepsilon)^2\,I_{r_j-1}(\lambda)}.
\]
\end{enumerate}
\end{proposition}

\begin{proof}
Let $R_{1-\varepsilon}$ be given by Lemma~\ref{lem:duality}(d) for $\alpha=1-\varepsilon$, and put $H_0=\max\{2,R_{1-\varepsilon}\}$ and $\gamma=\varepsilon^4/2$. Let $\lambda,N,J,(r_j),(w_j)$ be as in the statement, and write $\hat h_j=I_{r_j-1}(\lambda)$.

\emph{Step 1: a finite model.} Lemma~\ref{lem:discretize} with $R=\max_jr_j$ provides a finite set $F\subset K$ and a full-support probability vector $p^0$ on $F$ with $I^F_{r_j}(p^0)\ge\hat h_j\ge H_0\ge R_{1-\varepsilon}$ for all $j$. By Lemma~\ref{lem:duality}(d),
\[
\Phi_{r_j}(p^0)\ge(1-\varepsilon)I^F_{r_j}(p^0)\ge(1-\varepsilon)\hat h_j.
\]

\emph{Step 2: tilted measures.} Apply Lemma~\ref{lem:tilt} to $p^0$, the scales $r_1,\dots,r_J$, $\delta=\varepsilon$ and the weights $w_1,\dots,w_J$, and let $p,q_j,c_j,U_j$ be as there. Put $g_j=\Phi_{r_j}(p)$ and $B_j=\log\frac1{\varepsilon w_j}$. Then
\begin{equation}\label{eq:gj}
c_j\ge g_j\ge(1-\varepsilon)\Phi_{r_j}(p^0)\ge(1-\varepsilon)^2\hat h_j\ge(1-\varepsilon)^2H_0\ge1,
\end{equation}
where the last inequality uses $\varepsilon<1/4$ and $H_0\ge2$. Let $\zeta_j=q_j$. If $A\subset F$ is nonempty with $\diam(A,d)\le2^{-r_j}$, then $A\in\cA_{r_j}(F)$, so $\zeta_j(A)\le2^{-c_j}\le2^{-(1-\varepsilon)^2\hat h_j}$ by Lemma~\ref{lem:tilt}(b) and \eqref{eq:gj}. This proves (ii).

\emph{Step 3: a large deviation estimate.} By Lemma~\ref{lem:tilt}(c), $0\le U_j\le c_j+B_j$ on $F$. By the convexity of $u\mapsto2^u$ on $[0,c_j+B_j]$, we have $2^{U_j}\le1+\frac{2^{c_j+B_j}-1}{c_j+B_j}U_j$. Integrating with respect to $p$ and using the last part of Lemma~\ref{lem:tilt}, we get $2^{c_j}\le1+\frac{2^{c_j+B_j}-1}{c_j+B_j}g_j$, and hence, as $c_j\ge1$,
\[
\frac{g_j}{c_j+B_j}\ge\frac{2^{c_j}-1}{2^{c_j+B_j}-1}\ge\frac{2^{c_j}-1}{2^{c_j+B_j}}\ge2^{-B_j-1},\qquad\text{that is,}\qquad c_j+B_j\le2^{B_j+1}g_j=\frac{2g_j}{\varepsilon w_j}.
\]
Let $x_0,\dots,x_{N-1}$ be independent $F$-valued random variables with law $p$. The random variables $U_j(x_0),\dots,U_j(x_{N-1})$ take values in $[0,c_j+B_j]$ and have mean $g_j$, so Lemma~\ref{lem:hoeffding} with $\eta=\varepsilon g_j$ gives
\[
p^{\otimes N}\Big\{\sum_{i=0}^{N-1}U_j(x_i)\le(1-\varepsilon)Ng_j\Big\}\le\exp\Big(-\frac{2N\varepsilon^2g_j^2}{(c_j+B_j)^2}\Big)\le\exp\Big(-\frac{N\varepsilon^4w_j^2}{2}\Big)=\exp(-\gamma Nw_j^2).
\]
Let $G\subset F^N$ be the set of those $x=(x_0,\dots,x_{N-1})$ with $\sum_{i=0}^{N-1}U_j(x_i)>(1-\varepsilon)Ng_j$ for every $1\le j\le J$. By the union bound and the assumption on the weights, $p^{\otimes N}(G)\ge1/2$. Define $\Theta=p^{\otimes N}(\,\cdot\mid G)$.

\emph{Step 4: proof of (i).} Fix $j$ and a nonempty set $B\subset F^N$ with $\diam(\pi_i(B),d)\le2^{-r_j}$ for $0\le i<N$. Since $B\subset\prod_i\pi_i(B)$ and $\pi_i(B)\in\cA_{r_j}(F)$, Lemma~\ref{lem:tilt}(b) gives
\[
q_j^{\otimes N}(B)\le\prod_{i=0}^{N-1}q_j(\pi_i(B))\le2^{-Nc_j}.
\]
For $x\in G$ we have, by the definition of $U_j$,
\[
\log\frac{p^{\otimes N}(x)}{q_j^{\otimes N}(x)}=\sum_{i=0}^{N-1}\log\frac{p_{x_i}}{q_{j,x_i}}=\sum_{i=0}^{N-1}\big(c_j-U_j(x_i)\big)\le N\big(c_j-(1-\varepsilon)g_j\big).
\]
Consequently, using \eqref{eq:gj},
\[
\Theta(B)\le2\,p^{\otimes N}(B\cap G)\le2\cdot2^{N(c_j-(1-\varepsilon)g_j)}\,q_j^{\otimes N}(B)\le2^{1-(1-\varepsilon)Ng_j}\le2^{1-(1-\varepsilon)^3N\hat h_j}.\qedhere
\]
\end{proof}

\subsection{The lower bound}

\begin{proposition}\label{prop:lower}
For every $\lambda\in\M(K)$,
\[
\lmdimH(X,D,\sigma)\ge\rid(K,d,\lambda).
\]
\end{proposition}

\begin{proof}
We may assume that $\rid(K,d,\lambda)>0$. Fix $0<s<\rid(K,d,\lambda)$ and $0<\varepsilon<1/4$, and put $a=(1-\varepsilon)^6s$. We shall prove that
\begin{equation}\label{eq:lower-goal}
\lmdimH(X,D,\sigma)\ge(1-\varepsilon)a=(1-\varepsilon)^7s;
\end{equation}
letting $\varepsilon\to0$ and $s\to\rid(K,d,\lambda)$ then gives the proposition.

Let $H_0=H_0(\varepsilon)$ and $\gamma=\gamma(\varepsilon)$ be the constants given by Proposition~\ref{prop:block-frostman}. By \eqref{eq:rid-dyadic} we can choose an integer $m\ge2$ such that
\begin{equation}\label{eq:choice-m}
I_k(\lambda)\ge sk\quad\text{for all }k\ge m-1,\qquad s(m-1)\ge H_0,\qquad m\ge2/\varepsilon.
\end{equation}

\emph{Scales.} For $j\ge1$ let $r_j=\lceil(1+\varepsilon)^{j-1}m\rceil$. Then $r_1=m$ and, as $\varepsilon(1+\varepsilon)^{j-1}m\ge\varepsilon m\ge2$,
\begin{equation}\label{eq:scales}
r_j+1\le(1+\varepsilon)^jm\le r_{j+1}\le(1+\varepsilon)r_j+1\le(1+2\varepsilon)r_j;
\end{equation}
in particular, $(r_j)$ is strictly increasing. Put $\hat h_j=I_{r_j-1}(\lambda)$. As $r_j-1\ge m-1$, \eqref{eq:choice-m} gives $\hat h_j\ge s(r_j-1)$, and since $r_j\ge m\ge2/\varepsilon$ we have $r_j-1\ge(1-\varepsilon)r_j$. Hence
\begin{equation}\label{eq:hhat}
\hat h_j\ge(1-\varepsilon)s\,r_j\qquad\text{and}\qquad\hat h_j\ge s(m-1)\ge H_0\qquad(j\ge1).
\end{equation}
For $N\ge1$ let
\[
J_N=\min\big\{j\ge1:\ (1-\varepsilon)^2\hat h_j\ge aN\big\},
\]
which is finite since $\hat h_j\to\infty$. By \eqref{eq:hhat}, $(1-\varepsilon)^2\hat h_j\ge aN$ as soon as $(1-\varepsilon)^3sr_j\ge aN$; together with \eqref{eq:scales} this gives $r_{J_N}\le\max\{m,(1+2\varepsilon)aN/((1-\varepsilon)^3s)\}$, and since $r_j\ge(1+\varepsilon)^{j-1}m$, we conclude that $J_N=O(\log N)$ as $N\to\infty$.

\emph{Weights.} For $1\le j\le J_N$ let $w_{j,N}=j^{-2}\big/\sum_{\ell=1}^{J_N}\ell^{-2}$. As $\sum_{\ell\ge1}\ell^{-2}<2$, we have $w_{j,N}\ge1/(2J_N^2)$, and hence
\[
\sum_{j=1}^{J_N}\exp\big(-\gamma Nw_{j,N}^2\big)\le J_N\exp\Big(-\frac{\gamma N}{4J_N^4}\Big)\xrightarrow[N\to\infty]{}0.
\]
Let $N_0$ be such that for all $N\ge N_0$ the left-hand side is at most $1/2$ and $aN\ge1$.

\emph{Measures.} Fix $N\ge N_0$. By \eqref{eq:hhat}, Proposition~\ref{prop:block-frostman} applies to $\lambda$, $N$, $J=J_N$, the scales $r_1,\dots,r_{J_N}$ and the weights $w_{1,N},\dots,w_{J_N,N}$. Let $F_N\subset K$, $\Theta_N$ and $\zeta_{1,N},\dots,\zeta_{J_N,N}$ be the resulting objects, and write $\zeta_N=\zeta_{J_N,N}$. Viewing $\Theta_N$ as a measure on $K^{\{0,\dots,N-1\}}$ and $\zeta_N$ as a measure on $K$, define the product measure
\[
\mu_N=\zeta_N^{\otimes\Z_{<0}}\otimes\Theta_N\otimes\zeta_N^{\otimes\Z_{\ge N}}\in\M(X);
\]
that is, under $\mu_N$ the block $(x_0,\dots,x_{N-1})$ has law $\Theta_N$, every coordinate $x_i$ with $i\notin[0,N)$ has law $\zeta_N$, and the block and these coordinates are independent. The measure $\mu_N$ is supported on $F_N^{\Z}$.

We shall use the following two inequalities, valid for all $x,y\in X$:
\begin{equation}\label{eq:coord}
d(x_i,y_i)\le D_N(x,y)\quad(0\le i<N),\qquad d(x_{N+\ell},y_{N+\ell})\le2^{\ell+1}D_N(x,y)\quad(\ell\ge0).
\end{equation}
The first one follows from the term with index $0$ in $D(\sigma^ix,\sigma^iy)$, the second one from the term with index $\ell+1$ in $D(\sigma^{N-1}x,\sigma^{N-1}y)$.

\emph{Estimate at dyadic scales.} Let $k\ge m$ and let $E\subset X$ be a Borel set with $\diam(E,D_N)\le2^{-k}$. We claim that
\begin{equation}\label{eq:mass-k}
\mu_N(E)\le2^{1-aNk}.
\end{equation}
As $\mu_N(E)=\mu_N(E\cap F_N^{\Z})$, we may assume that $\emptyset\ne E\subset F_N^{\Z}$. Let $B=\{(x_0,\dots,x_{N-1}):\ x\in E\}\subset F_N^N$ and $A_\ell=\pi_{N+\ell}(E)\subset F_N$ for $\ell\ge0$. By \eqref{eq:coord}, $\diam(\pi_i(B),d)\le2^{-k}$ for $0\le i<N$ and $\diam(A_\ell,d)\le2^{\ell+1-k}$ for $\ell\ge0$.

\emph{Case 1: $m\le k<r_{J_N}$.} Choose $1\le j<J_N$ with $r_j\le k<r_{j+1}$. Then $\diam(\pi_i(B),d)\le2^{-r_j}$ for all $i$, and Proposition~\ref{prop:block-frostman}(i), \eqref{eq:hhat} and \eqref{eq:scales} give
\[
\mu_N(E)\le\Theta_N(B)\le2^{1-(1-\varepsilon)^3N\hat h_j}\le2^{1-(1-\varepsilon)^4sNr_j}\le2^{1-\frac{(1-\varepsilon)^4}{1+2\varepsilon}sNk}\le2^{1-aNk},
\]
where in the last step we used $(1-\varepsilon)^2(1+2\varepsilon)\le1$.

\emph{Case 2: $k\ge r_{J_N}$.} Write $r=r_{J_N}$ and $\hat h=\hat h_{J_N}$. As in Case~1, $\Theta_N(B)\le2^{1-(1-\varepsilon)^3N\hat h}\le2^{1-(1-\varepsilon)^4sNr}\le2^{1-aNr}$. For $0\le\ell\le k-r-1$ we have $\diam(A_\ell,d)\le2^{\ell+1-k}\le2^{-r}$, so Proposition~\ref{prop:block-frostman}(ii) and the definition of $J_N$ give $\zeta_N(A_\ell)\le2^{-(1-\varepsilon)^2\hat h}\le2^{-aN}$. Since $E$ is contained in the cylinder set $\{x:\ (x_0,\dots,x_{N-1})\in B,\ x_{N+\ell}\in A_\ell\text{ for }0\le\ell<k-r\}$, the independence structure of $\mu_N$ yields
\[
\mu_N(E)\le\Theta_N(B)\prod_{\ell=0}^{k-r-1}\zeta_N(A_\ell)\le2^{1-aNr}\cdot2^{-aN(k-r)}=2^{1-aNk}.
\]
This proves \eqref{eq:mass-k}.

\emph{Frostman bound.} Let $E\subset X$ be a Borel set with $0<\diam(E,D_N)<2^{-m}$, and choose $k\ge m$ with $2^{-(k+1)}\le\diam(E,D_N)<2^{-k}$. Since $aN\ge1$ and $\varepsilon k\ge\varepsilon m\ge2$, we have $\varepsilon aNk\ge2aN\ge(1-\varepsilon)aN+1$, i.e.\ $1-aNk\le-(1-\varepsilon)aN(k+1)$. Hence, by \eqref{eq:mass-k},
\[
\mu_N(E)\le2^{-(1-\varepsilon)aN(k+1)}\le\diam(E,D_N)^{(1-\varepsilon)aN}.
\]
Moreover, $\mu_N$ has no atoms: by Proposition~\ref{prop:block-frostman}(ii) applied to singletons and the definition of $J_N$, $\zeta_N(\{z\})\le2^{-aN}\le1/2$ for every $z\in F_N$, so $\mu_N(\{x\})\le\prod_{i\ge N}\zeta_N(\{x_i\})=0$ for every $x\in X$. Therefore Lemma~\ref{lem:mdp} applies to $(X,D_N)$, $\mu_N$, $\delta=2^{-m}$ and $t=(1-\varepsilon)aN$, and gives $\dimH(X,D_N,2^{-m})\ge(1-\varepsilon)aN$ for every $N\ge N_0$. As $\dimH(X,D_N,\varepsilon')$ is nonincreasing in $\varepsilon'$, we obtain $\liminf_N\frac1N\dimH(X,D_N,\varepsilon')\ge(1-\varepsilon)a$ for every $0<\varepsilon'\le2^{-m}$, which proves \eqref{eq:lower-goal}.
\end{proof}

\subsection{Proof of Theorem~\ref{thm:A}}

By Proposition~\ref{prop:lower}, $\lmdimH(X,D,\sigma)\ge\sup_{\mu\in\M(K)}\rid(K,d,\mu)$, and by the upper bound proved above, $\umdimH(X,D,\sigma)\le\sup_{\mu\in\M(K)}\rid(K,d,\mu)$. Since $\lmdimH\le\umdimH$, the lower and upper mean Hausdorff dimensions of $(X,D,\sigma)$ coincide and are equal to $\sup_{\mu\in\M(K)}\rid(K,d,\mu)$. \qed

\begin{remark}\label{rem:one-sided}
The same proofs apply to the one-sided full shift $(K^{\N_0},D^+,\sigma)$, where
\[
D^+(x,y)=\sum_{n\ge0}2^{-n}d(x_n,y_n).
\]
In Lemma~\ref{lem:window-diam} one uses the windows $\bigvee_{0\le j\le M}\pi_j^{-1}\cQ$, whose $D^+$-diameter is at most $3r$ provided that $2^{-M}\diam(K,d)\le r$. In Lemma~\ref{lem:window-entropy} one uses the identity $h_\nu\big(\sigma,\bigvee_{j=0}^{M}\sigma^{-j}\cR\big)=h_\nu(\sigma,\cR)$, which is valid for non-invertible maps as well. In the proof of Proposition~\ref{prop:lower} the negative coordinates are simply absent, while \eqref{eq:coord} holds verbatim. Hence Theorem~\ref{thm:A}, and with it all the results stated in the introduction, hold for one-sided full shifts as well.
\end{remark}

\section{Countable alphabets: proofs of Corollaries~\ref{cor:C} and~\ref{cor:D}}\label{sec:C}

\subsection{The dichotomy}

The dichotomy of Corollary~\ref{cor:C}(1) is a consequence of the following lemma, which holds for purely atomic measures on arbitrary compact metric spaces.

\begin{lemma}\label{lem:boost}
Let $(K,d)$ be a compact metric space and let $\nu\in\M(K)$ be purely atomic with $\rid(K,d,\nu)>0$. Then there exists a purely atomic measure $\mu\in\M(K)$, with the same atoms as $\nu$, such that $\rid(K,d,\mu)=\infty$.
\end{lemma}

\begin{proof}
Write $\nu=\sum_{i\ge1}p_i\delta_{x_i}$ with pairwise distinct points $x_i$ and $p_i>0$. The set of atoms is infinite, since otherwise $H_\nu(\cQ)$ would be bounded by the logarithm of the number of atoms for every partition $\cQ$, and $\rid(\nu)$ would vanish. Let $\tau(m)=\sum_{i>m}p_i$ and choose integers $0=m_1<m_2<m_3<\cdots$ such that $\tau(m_n)\le2^{-n^2}$ for $n\ge2$. Put
\[
F_n=\{x_i:\ m_n<i\le m_{n+1}\},\qquad\beta_n=\nu(F_n)\qquad(n\ge1).
\]
Then $\beta_n>0$, $\sum_n\beta_n=1$ and $\beta_n\le2^{-n^2}$ for $n\ge2$; consequently $H(\beta_1,\beta_2,\dots)<\infty$ and $Z:=\sum_nn\beta_n<\infty$. Let $\nu_n=\beta_n^{-1}\nu(\,\cdot\cap F_n)$ and
\[
\mu=\frac1Z\sum_{n\ge1}n\beta_n\nu_n,
\]
which is a purely atomic probability measure with the same atoms as $\nu$.

Let $\cQ$ be a partition of $K$. For $Q\in\cQ$ we have $\nu(Q)=\sum_n\beta_n\nu_n(Q)$, and in particular $\nu(Q)\ge\beta_n\nu_n(Q)$ for every $n$. Hence
\begin{align*}
H_\nu(\cQ)=\sum_{Q\in\cQ}\sum_{n\ge1}\beta_n\nu_n(Q)\log\frac1{\nu(Q)}&\le\sum_{Q\in\cQ}\sum_{n\ge1}\beta_n\nu_n(Q)\log\frac1{\beta_n\nu_n(Q)}\\
&=H(\beta_1,\beta_2,\dots)+\sum_{n\ge1}\beta_nH_{\nu_n}(\cQ).
\end{align*}
Fix $M\ge1$ and put $C_M=H(\beta_1,\beta_2,\dots)+\sum_{n<M}\beta_n\log|F_n|<\infty$. As $H_{\nu_n}(\cQ)\le\log|F_n|$, we get $\sum_{n\ge M}\beta_nH_{\nu_n}(\cQ)\ge H_\nu(\cQ)-C_M$. On the other hand, by Lemma~\ref{lem:entropy}(ii),
\[
H_\mu(\cQ)\ge\frac1Z\sum_{n\ge1}n\beta_nH_{\nu_n}(\cQ)\ge\frac MZ\sum_{n\ge M}\beta_nH_{\nu_n}(\cQ)\ge\frac MZ\big(H_\nu(\cQ)-C_M\big).
\]
Taking the infimum over all partitions $\cQ$ with $\diam(\cQ,d)\le\varepsilon$ gives $H_\mu(\varepsilon)\ge\frac MZ(H_\nu(\varepsilon)-C_M)$, and therefore $\rid(\mu)\ge\frac MZ\rid(\nu)$. Since $M$ is arbitrary and $\rid(\nu)>0$, we obtain $\rid(\mu)=\infty$.
\end{proof}

\begin{proof}[Proof of Corollary~\ref{cor:C}]
(1) If $K$ is countable, then every $\nu\in\M(K)$ is purely atomic. Hence, by Lemma~\ref{lem:boost}, if $\rid(\nu)>0$ for some $\nu\in\M(K)$, then $\rid(\mu)=\infty$ for some $\mu\in\M(K)$. Thus $\sup_{\mu\in\M(K)}\rid(K,d,\mu)\in\{0,\infty\}$, and the second assertion follows from Theorem~\ref{thm:A}.

(2) Apply Theorem~\ref{thm:F}, proved in Section~\ref{sec:sharp}, to a nondecreasing sequence $(N_m)$ of positive integers such that $b_m=\log N_m$ satisfies $b_m/m\to\infty$ and $\sum_m1/b_m=\infty$, for instance $N_m=2^{\lceil m\log(m+2)\rceil}$. The resulting space $(K_\infty,d_\infty)$ is countable and compact, and $\mdimH(K_\infty^{\Z},D_\infty,\sigma)=\infty$.
\end{proof}

\subsection{Comparison with Hausdorff and box dimensions}

\begin{lemma}\label{lem:box}
For every compact metric space $(K,d)$,
\[
\dimH(K,d)\le\sup_{\mu\in\M(K)}\rid(K,d,\mu)\le\ldimB(K,d).
\]
\end{lemma}

\begin{proof}
\emph{Upper bound.} Let $\varepsilon>0$ and let $S=\{x_1,\dots,x_n\}$ be an $\varepsilon$-separated set of maximal cardinality $n=\#(K,d,\varepsilon)$. Every $y\in K$ satisfies $d(y,S)<\varepsilon$, since otherwise $S\cup\{y\}$ would be $\varepsilon$-separated. Hence the sets $Q_i=B(x_i,\varepsilon)\setminus\bigcup_{l<i}B(x_l,\varepsilon)$ form a partition of $K$ (after discarding empty sets) with $\diam(Q_i,d)\le2\varepsilon$. Consequently, for every $\mu\in\M(K)$, $H_\mu(2\varepsilon)\le\log\#(K,d,\varepsilon)$ by Lemma~\ref{lem:entropy}(i), and so
\[
\rid(K,d,\mu)=\liminf_{\varepsilon\to0}\frac{H_\mu(2\varepsilon)}{\log(1/(2\varepsilon))}\le\liminf_{\varepsilon\to0}\frac{\log\#(K,d,\varepsilon)}{\log(1/\varepsilon)-1}=\ldimB(K,d).
\]

\emph{Lower bound.} We may assume $\dimH(K,d)>0$. Fix $0<c<1$, let $\delta_0=\delta_0(c)$ be as in Lemma~\ref{lem:frostman}, let $0<\delta<\delta_0$ be such that $\dimH(K,d,\delta)>0$, and let $0<t<c\cdot\dimH(K,d,\delta)$. Lemma~\ref{lem:frostman} gives $\nu\in\M(K)$ with $\nu(E)\le\diam(E,d)^t$ whenever $\diam(E,d)<\delta/6$. If $\cQ$ is a partition of $K$ with $\diam(\cQ,d)\le\varepsilon<\delta/6$, then $\nu(Q)\le\varepsilon^t$ for all $Q\in\cQ$, so that $H_\nu(\cQ)\ge t\log(1/\varepsilon)$. Hence $H_\nu(\varepsilon)\ge t\log(1/\varepsilon)$ for $\varepsilon<\delta/6$, and $\rid(K,d,\nu)\ge t$. Therefore $\sup_\mu\rid(K,d,\mu)\ge c\cdot\dimH(K,d,\delta)$ for every $0<\delta<\delta_0(c)$. Letting $\delta\to0$ and then $c\to1$ gives the lower bound.
\end{proof}

Lemma~\ref{lem:box} together with Theorem~\ref{thm:A} proves the inequalities stated in Remark~\ref{rem:box}.

\begin{proof}[Proof of Corollary~\ref{cor:D}]
By Lemma~\ref{lem:box}, $\sup_{\mu\in\M(K)}\rid(K,d,\mu)\le\ldimB(K,d)<\infty$. By Corollary~\ref{cor:C}(1), this supremum belongs to $\{0,\infty\}$, hence it equals $0$, and Theorem~\ref{thm:A} shows that the mean Hausdorff dimension of $(K^{\Z},D,\sigma)$ vanishes.
\end{proof}

\section{Summable branching numbers: proof of Corollary~\ref{cor:E}}\label{sec:E}

Throughout this section, $(K,d)$ is a compact metric space with at least two points and $b_m=\log\#(K,d,2^{-m})$. Let $m_K\ge0$ be the least integer with $2^{-m_K}\le\diam(K,d)$, so that $b_m\ge1$ exactly for $m\ge m_K$.

\subsection{Box dimension and branching numbers}

\begin{lemma}\label{lem:dyadic}
\begin{enumerate}[label=\textup{(\alph*)}]
\item $\ldimB(K,d)=\infty$ if and only if $2^k/b_{2^k}\to0$ as $k\to\infty$.
\item $\sum_{k:\,2^k\ge m_K}2^k/b_{2^k}<\infty$ if and only if $\sum_{m\ge m_K}1/b_m<\infty$. In this case $\ldimB(K,d)=\infty$, and moreover $m/b_m\to0$ as $m\to\infty$.
\end{enumerate}
\end{lemma}

\begin{proof}
(a) If $\ldimB(K,d)=\infty$, then $b_m/m\to\infty$, and in particular $2^k/b_{2^k}\to0$. Conversely, suppose that $2^k/b_{2^k}\to0$. For $m\ge1$ let $k$ be such that $2^k\le m<2^{k+1}$. Since $(b_m)$ is nondecreasing,
\[
\frac{b_m}{m}\ge\frac{b_{2^k}}{2^{k+1}}\xrightarrow[m\to\infty]{}\infty,
\]
so $\ldimB(K,d)=\liminf_mb_m/m=\infty$.

(b) The sequence $(1/b_m)_{m\ge m_K}$ is positive and nonincreasing, so the equivalence is Cauchy's condensation test. If the series converge, then $2^k/b_{2^k}\to0$ and (a) gives $\ldimB(K,d)=\infty$. Finally, for a nonincreasing summable sequence $(a_m)$ we have $\frac m2a_m\le\sum_{m/2<i\le m}a_i\to0$; applied to $a_m=1/b_m$ this gives $m/b_m\to0$.
\end{proof}

In the remainder of this section we assume that $\sum_{m\ge m_K}1/b_m<\infty$. For every $m\ge0$ we fix a $2^{-m}$-separated set $\Lambda_m\subset K$ of maximal cardinality $|\Lambda_m|=2^{b_m}$, and we denote by $\nu_m$ the uniform probability measure on $\Lambda_m$. Any set of diameter smaller than $2^{-m}$ contains at most one point of $\Lambda_m$, and so does every open ball $B(x,r)$ with $0<r\le2^{-m-1}$, since any two of its points are at distance less than $2r\le2^{-m}$. In particular,
\begin{equation}\label{eq:nu-m}
\nu_m(B(x,r))\le2^{-b_m}\qquad\text{for all }x\in K\text{ and }0<r\le2^{-m-1}.
\end{equation}

\subsection{A direct proof}

We first prove Corollary~\ref{cor:E} directly, by exhibiting measures on $K^{\Z}$ with good bounds on the measure of Bowen balls. For a t.d.s.\ $(X,d,T)$, $x\in X$, $n\ge1$ and $r>0$, let $B_n(x,r)=\{y\in X:\ d_n(x,y)<r\}$ denote the open Bowen ball.

\begin{lemma}[Dynamical mass distribution principle]\label{lem:dmdp}
Let $(X,d,T)$ be a t.d.s.\ and $s>0$. Suppose that there exist $\varepsilon_0>0$, $C\ge1$ and measures $\mu_n\in\M(X)$, $n\ge1$, such that
\[
\mu_n\big(B_n(x,r)\big)\le C^nr^{sn}\qquad\text{for all }n\ge1,\ x\in X\text{ and }0<r<\varepsilon_0.
\]
Then $\lmdimH(X,d,T)\ge s$.
\end{lemma}

\begin{proof}
Fix $0<s'<s$ and put $\varepsilon_1=\min\{\varepsilon_0,C^{-1/(s-s')}\}$. Let $n\ge1$ and let $E\subset X$ be a Borel set with $t=\diam(E,d_n)<\varepsilon_1$. If $t=0$, then $E$ is empty or a singleton $\{x\}$, and $\mu_n(E)\le\mu_n(B_n(x,r))\le C^nr^{sn}$ for every small $r>0$, so $\mu_n(E)=0$. If $t>0$, then $E\subset B_n(x,r)$ for $x\in E$ and every $r\in(t,\varepsilon_1)$, so $\mu_n(E)\le C^nt^{sn}$. As $Ct^{s-s'}\le C\varepsilon_1^{s-s'}\le1$, we get
\[
\mu_n(E)\le\big(Ct^{s-s'}\big)^nt^{s'n}\le\diam(E,d_n)^{s'n}.
\]
By Lemma~\ref{lem:mdp}, $\dimH(X,d_n,\varepsilon_1)\ge s'n$ for all $n\ge1$. Hence $\liminf_n\frac1n\dimH(X,d_n,\varepsilon)\ge s'$ for all $0<\varepsilon\le\varepsilon_1$, so $\lmdimH(X,d,T)\ge s'$. Letting $s'\to s$ concludes the proof.
\end{proof}

\begin{lemma}\label{lem:bowen-balls}
For every $s>0$ there exist $C_s\ge1$ and $\varepsilon_s>0$ such that for every $n\ge1$ there exists $\mu_n\in\M(K^{\Z})$ with
\[
\mu_n\big(B_n(x,r)\big)\le C_s^nr^{sn}\qquad\text{for all }x\in K^{\Z}\text{ and }0<r<\varepsilon_s,
\]
where $B_n(x,r)$ denotes the Bowen ball for the full shift $(K^{\Z},D,\sigma)$.
\end{lemma}

\begin{proof}
By Lemma~\ref{lem:dyadic}(b), $b_m/m\to\infty$. Choose an integer $m_0\ge\max\{1,m_K\}$ such that
\[
b_m>2ms\quad\text{for all }m\ge m_0\qquad\text{and}\qquad s\sum_{m\ge m_0}\frac1{b_m}<\frac12.
\]
Fix $n\ge1$ and put $L_n=\lfloor n/2\rfloor$ and $m_\ell=m_0+\ell$ for $0\le\ell\le L_n$. The integers $N_{\ell,n}=\lceil ns/b_{m_\ell}\rceil$, $0\le\ell<L_n$, satisfy
\[
\sum_{\ell=0}^{L_n-1}N_{\ell,n}\le L_n+ns\sum_{\ell=0}^{L_n-1}\frac1{b_{m_\ell}}\le\frac n2+ns\sum_{m\ge m_0}\frac{1}{b_m}\le n,
\]
and we put $R_n=n-\sum_{\ell<L_n}N_{\ell,n}\ge0$. Fix $z^\ast\in K$ and let $\mu_n$ be the product measure on $K^{\Z}$ under which the coordinates are independent and distributed as follows: $x_i$ has law $\delta_{z^\ast}$ for $i<0$; the coordinates $0,\dots,n-1$ are divided into consecutive blocks of lengths $N_{0,n},N_{1,n},\dots,N_{L_n-1,n},R_n$, the coordinates in the $\ell$-th block having law $\nu_{m_\ell}$ and those in the last block having law $\delta_{z^\ast}$; and $x_i$ has law $\nu_{m_{L_n}}$ for $i\ge n$. Schematically,
\begin{align*}
\mu_n={}&\big(\delta_{z^\ast}\big)^{\otimes\Z_{<0}}\otimes\underbrace{\nu_{m_0}\otimes\dots\otimes\nu_{m_0}}_{N_{0,n}}\otimes\dots\otimes\underbrace{\nu_{m_{L_n-1}}\otimes\dots\otimes\nu_{m_{L_n-1}}}_{N_{L_n-1,n}}\\
&\otimes\underbrace{\delta_{z^\ast}\otimes\dots\otimes\delta_{z^\ast}}_{R_n}\otimes\big(\nu_{m_{L_n}}\big)^{\otimes\Z_{\ge n}},
\end{align*}
where the first factor $\nu_{m_0}$ sits at the coordinate $0$.
For $0\le\ell\le L_n$ let $\rho_\ell=2^{-m_\ell}=2^{-(m_0+\ell)}$, and set $C_s=2^{s(m_0+2)}$ and $\varepsilon_s=\rho_0/2=2^{-m_0-1}$; note that $C_s$ and $\varepsilon_s$ do not depend on $n$. Let $x\in K^{\Z}$ and $0<r<\varepsilon_s$. Considering the terms with index $0$ in $D(\sigma^ix,\sigma^iy)$, $0\le i<n$, and the terms with index $j\ge1$ in $D(\sigma^{n-1}x,\sigma^{n-1}y)$, we see that
\[
B_n(x,r)\subset\Big\{y\in K^{\Z}:\ d(x_i,y_i)<r\ (0\le i<n),\ d(x_{n-1+j},y_{n-1+j})<2^jr\ (j\ge1)\Big\}.
\]
Hence $\mu_n(B_n(x,r))$ is bounded by the product of the $\mu_n$-probabilities of the corresponding one-coordinate events, each of which is a ball in $K$.

\emph{Case 1: $\rho_{L_n}\le2r<\rho_0$.} Take $\ell\in\{0,\dots,L_n-1\}$ with $\rho_{\ell+1}\le2r<\rho_\ell$. For $i\le\ell$ we have $r<\rho_\ell/2\le2^{-m_i-1}$, so by \eqref{eq:nu-m} each coordinate in the $i$-th block contributes a factor at most $2^{-b_{m_i}}$. Bounding the remaining factors by $1$ and using $N_{i,n}b_{m_i}\ge ns$, we get
\[
\mu_n\big(B_n(x,r)\big)\le\prod_{i=0}^{\ell}2^{-N_{i,n}b_{m_i}}\le2^{-(\ell+1)ns}=\big(2^{m_0}\rho_{\ell+1}\big)^{ns}\le\big(2^{m_0+1}r\big)^{ns}\le C_s^nr^{ns}.
\]

\emph{Case 2: $2r<\rho_{L_n}$.} Take $q\ge0$ with $\rho_{L_n}2^{-(q+1)}\le2r<\rho_{L_n}2^{-q}$. For $\ell<L_n$ we have $r<\rho_\ell/2$, so each coordinate in the $\ell$-th block contributes a factor at most $2^{-b_{m_\ell}}$; and for $1\le j\le q$ we have $2^jr<\rho_{L_n}/2$, so each of the coordinates $n-1+j$, $1\le j\le q$, contributes a factor at most $2^{-b_{m_{L_n}}}$. Since $b_{m_{L_n}}>2s\,m_{L_n}=2s(m_0+L_n)\ge ns$, we obtain
\begin{align*}
\mu_n\big(B_n(x,r)\big)&\le2^{-nsL_n}\cdot2^{-q\,b_{m_{L_n}}}\le\big(2^{-L_n-q}\big)^{ns}\\
&=\big(2^{m_0+1}\rho_{L_n}2^{-(q+1)}\big)^{ns}\le\big(2^{m_0+2}r\big)^{ns}=C_s^nr^{ns}.
\end{align*}
As $2r<\rho_0$, the two cases cover all $0<r<\varepsilon_s$.
\end{proof}

\begin{proof}[First proof of Corollary~\ref{cor:E}]
Let $s>0$. Lemma~\ref{lem:bowen-balls} shows that the hypothesis of Lemma~\ref{lem:dmdp} is satisfied, so that $\lmdimH(K^{\Z},D,\sigma)\ge s$. As $s$ is arbitrary, the corollary follows.
\end{proof}

\subsection{A proof via Theorem~\ref{thm:A}}

By Theorem~\ref{thm:A}, it suffices to find probability measures on the alphabet $K$ with arbitrarily large lower R\'enyi information dimension. Following the idea of using the summable sequence $(1/b_m)$ as weights, for $M\ge m_K$ we put
\[
Z_M=\sum_{m\ge M}\frac1{b_m}\qquad\text{and}\qquad\mu_M=\frac1{Z_M}\sum_{m\ge M}\frac{1}{b_m}\,\nu_m\in\M(K).
\]

\begin{lemma}\label{lem:weights}
For every $M\ge m_K$ we have $I_k(\mu_M)\ge(k-M)/Z_M$ for all $k>M$. In particular, $\rid(K,d,\mu_M)\ge1/Z_M$.
\end{lemma}

\begin{proof}
Let $k>M$ and let $\cQ$ be a partition of $K$ with $\diam(\cQ,d)\le2^{-k}$. For $M\le m<k$, every atom of $\cQ$ has diameter smaller than $2^{-m}$ and therefore contains at most one point of $\Lambda_m$; as $\nu_m$ is uniform on $\Lambda_m$, this gives $H_{\nu_m}(\cQ)=\log|\Lambda_m|=b_m$. By Lemma~\ref{lem:entropy}(ii),
\[
H_{\mu_M}(\cQ)\ge\frac1{Z_M}\sum_{m\ge M}\frac1{b_m}H_{\nu_m}(\cQ)\ge\frac1{Z_M}\sum_{M\le m<k}\frac{1}{b_m}\,b_m=\frac{k-M}{Z_M}.
\]
Taking the infimum over $\cQ$ gives the first claim, and the second one follows from \eqref{eq:rid-dyadic}.
\end{proof}

\begin{proof}[Second proof of Corollary~\ref{cor:E}]
By Theorem~\ref{thm:A} and Lemma~\ref{lem:weights},
\[
\mdimH(K^{\Z},D,\sigma)\ge\rid(K,d,\mu_M)\ge\frac1{Z_M}\qquad\text{for every }M\ge m_K.
\]
As $Z_M$ is the tail of a convergent series, $Z_M\to0$ as $M\to\infty$, and hence the mean Hausdorff dimension of $(K^{\Z},D,\sigma)$ is infinite.
\end{proof}

\begin{remark}\label{rem:weights}
\begin{enumerate}[label=\textup{(\alph*)},wide]
\item A single measure of the form $\mu_{M}$ only provides the bound $\rid(\mu_M)\ge1/Z_M$. It is the freedom to take $M\to\infty$, allowed by the supremum in Theorem~\ref{thm:A}, that makes the argument work. Alternatively, since $\mu_{M}$ is purely atomic with positive lower R\'enyi information dimension, Lemma~\ref{lem:boost} provides a single (purely atomic) measure $\mu$ on $K$ with $\rid(\mu)=\infty$.
\item The two proofs are of a rather different nature. The first one is self-contained and provides, for each $n$, an explicit measure on $K^{\Z}$ with uniform Frostman-type bounds for Bowen balls; these measures are not invariant. The second one is shorter, and the measures it uses live on the alphabet, but it relies on the lower bound of Theorem~\ref{thm:A}, that is, on the multiscale block Frostman lemma.
\end{enumerate}
\end{remark}

\section{What the branching numbers determine: proof of Theorem~\ref{thm:F}}\label{sec:sharp}

In this section we prove Theorem~\ref{thm:F}. Section~\ref{subsec:snow-idea} describes informally the two kinds of spaces which appear in it, accumulated levels and accumulated snowflakes, and Section~\ref{subsec:nested} gives a general way to build compact ultrametric spaces with prescribed separation numbers from nested partitions. The spaces $K_0$ and $K_\infty$ are then constructed in Sections~\ref{subsec:levels} and~\ref{subsec:snow}, which together prove Theorem~\ref{thm:F}.

Throughout, $(N_m)_{m\ge0}$ is a nondecreasing sequence of positive integers, and we put
\[
b_m=\log N_m,\qquad n_0=N_0-1,\qquad n_m=N_m-N_{m-1}\quad(m\ge1).
\]
If $\#(K,d,2^{-m})=N_m$ for all $m$, then $n_m$ is the number of new points which become visible at the scale $2^{-m}$.

\subsection{Accumulated levels and accumulated snowflakes}\label{subsec:snow-idea}

\begin{figure}[ht]
\centering
\def\snowflake#1#2#3#4#5#6#7{%
  \foreach \a in {1,...,#4}{%
    \pgfmathsetmacro{\ang}{#6+360*\a/#4}%
    \pgfmathsetmacro{\xx}{#1+#3*cos(\ang)}%
    \pgfmathsetmacro{\yy}{#2+#3*sin(\ang)}%
    \draw (#1,#2) -- (\xx,\yy);%
    \ifnum#5>1\relax
      \pgfmathsetmacro{\len}{0.4*#3}%
      \pgfmathtruncatemacro{\dep}{#5-1}%
      \pgfmathsetmacro{\rot}{\ang+#7}%
      \edef\next{\noexpand\snowflake{\xx}{\yy}{\len}{#4}{\dep}{\rot}{#7}}%
      \next
    \else
      \draw[fill=white] (\xx,\yy) circle (1.2pt);%
    \fi
  }%
}
\begin{tikzpicture}[x=1cm,y=1cm,line cap=round,line join=round]
  \coordinate (O) at (8.4,0);
  \foreach \R/\h/\k in {6.9/13/3, 3.6/21/5, 1.85/27/7}{%
    \pgfmathsetmacro{\hs}{180-\h-5}\pgfmathsetmacro{\he}{180+\h+5}%
    \draw (O) ++(\hs:\R) arc (\hs:\he:\R);
    \pgfmathtruncatemacro{\km}{\k-1}%
    \foreach \i in {0,...,\km}{%
      \pgfmathsetmacro{\t}{180-\h+2*\h*\i/\km}%
      \draw[fill=white] (O) ++(\t:\R) circle (1.5pt);
    }
  }
  \node at (7.55,0) {$\cdots$};
  \fill (O) circle (1.4pt) node[right=2pt] {$0$};
  \node[anchor=west,font=\small] at (-0.5,2.55) {(a) Accumulated levels (snowflakes of length one)};
  \begin{scope}[yshift=-5.1cm]
    \snowflake{1.5}{0}{1.25}{3}{2}{-30}{0}
    \snowflake{4.9}{0}{0.75}{4}{3}{0}{45}
    \snowflake{6.75}{0}{0.28}{5}{2}{18}{0}
    \node at (7.55,0) {$\cdots$};
    \fill (8.4,0) circle (1.4pt) node[right=2pt] {$0$};
    \node[anchor=west,font=\small] at (-0.5,2.3) {(b) Accumulated snowflakes};
  \end{scope}
\end{tikzpicture}
\caption{(a) In the accumulated levels, the $n_m$ points which appear at the scale $2^{-m}$ are at distance $2^{-m}$ from each other and from $0$. (b) In the accumulated snowflakes, the new points are grouped into finite snowflakes, each of which branches over a long window of scales; the snowflakes become smaller and more ramified as they approach $0$. In the space $K_\infty$ of Theorem~\ref{thm:F}, the snowflakes are mixed with levels, which are not shown.}\label{fig:snowflakes}
\end{figure}
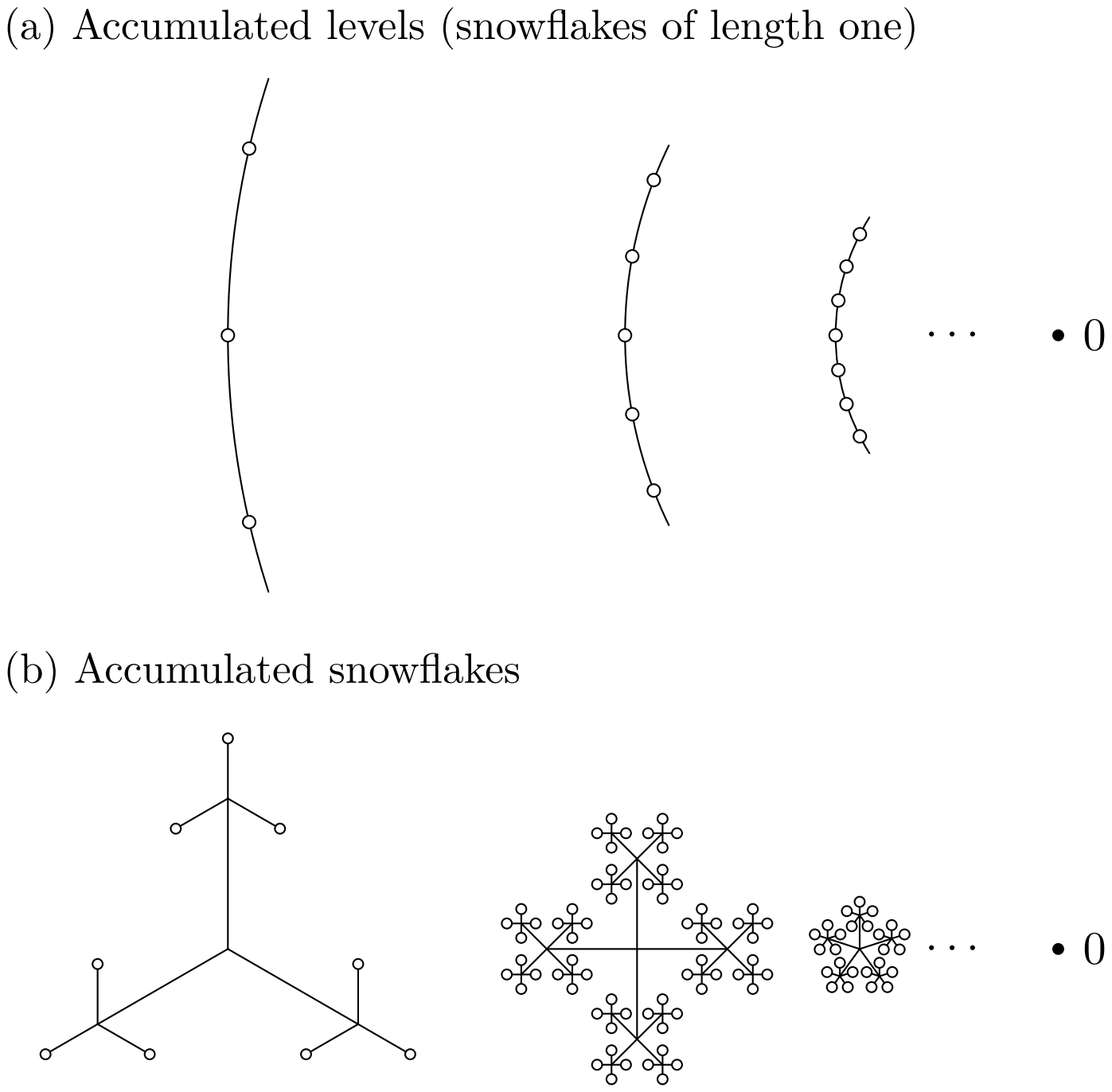

The space $K_0$ in Theorem~\ref{thm:F} consists of \emph{accumulated levels}, while $K_\infty$ is a mixture of \emph{accumulated snowflakes} and levels; see Figure~\ref{fig:snowflakes}. Both spaces consist of a point $0$ together with finitely many new points at each scale, which accumulate at $0$. They differ only in the way in which the $n_m$ points which appear at the scale $2^{-m}$ are arranged.

In the accumulated levels, the $n_m$ new points form a \emph{level}: they are at distance $2^{-m}$ from each other and from $0$, and at distance $2^{-j}$ from the points of every earlier level $j<m$. In Figure~\ref{fig:snowflakes}(a), the points of a level are drawn on an arc around $0$. All the points of a level separate from each other at the same scale, so a level is a snowflake of length one.

In the accumulated snowflakes, the new points are instead grouped into finite \emph{snowflakes}. A snowflake is born at some scale $2^{-f}$, at distance $2^{-f}$ from $0$. At that scale it splits into a number of branches, and at each of the following scales of a long window, all its branches split simultaneously into the same number of smaller branches, until all its points are separated; see Figure~\ref{fig:snowflakes}(b). The snowflakes become smaller and more ramified as they approach $0$.

The space $K_\infty$ is a mixture of snowflakes and levels. The snowflakes are the source of its complexity: they carry the measures which make the mean Hausdorff dimension of its full shift infinite. The levels play no role in this, and are only there to adjust the branching numbers: at each scale, the snowflakes use as many of the $n_m$ new points as they can while branching regularly, and the remaining new points form a level, so that $K_\infty$ has exactly the prescribed branching numbers.

The difference between the two arrangements is best seen through the measures they carry. The uniform measure on a level is spread out at the scale of that level, but at all smaller scales it is just a finite collection of atoms: it takes into account a single scale. A measure on the accumulated levels with positive lower R\'enyi information dimension therefore has to combine many levels, one for each scale, and when $b_m/m\to\infty$, Lemmas~\ref{lem:weights} and~\ref{lem:levels} show that such a measure exists exactly when $\sum_m1/b_m<\infty$. In contrast, the uniform measure on a snowflake is spread out at every scale at which the snowflake branches: \emph{a single measure takes into account all the scales of that snowflake at once}. In the product construction of the direct proof of Corollary~\ref{cor:E}, a block of coordinates distributed according to such a measure would deal with a whole window of scales, and not with a single one. This flexibility in the construction of Frostman measures is what allows the mean Hausdorff dimension to grow: the mass only has to be distributed among the snowflakes, rather than among the scales, and this is possible as soon as $b_m/m\to\infty$, whatever the value of $\sum_m1/b_m$ (Lemma~\ref{lem:snowflakes}).

\subsection{Ultrametric spaces from nested partitions}\label{subsec:nested}

Both spaces are constructed from nested partitions, by means of the following lemma. It turns a nested sequence of finite partitions $(\mathcal{B}_m)$ into a compact ultrametric space in which two points are at distance less than $2^{-m}$ exactly when they lie in the same element of $\mathcal{B}_m$, so that the separation numbers and the R\'enyi information dimensions can be read off from the partitions.

\begin{lemma}\label{lem:nested}
Let $K$ be a countable set and, for $m\ge0$, let $\mathcal{B}_m$ be a finite partition of $K$ such that $\mathcal{B}_{m+1}$ refines $\mathcal{B}_m$. Assume that
\begin{enumerate}[label=\textup{(\alph*)}]
\item any two distinct points of $K$ lie in different elements of $\mathcal{B}_m$ for some $m$;
\item if $B_m\in\mathcal{B}_m$ for $m\ge0$ and $B_0\supset B_1\supset\cdots$, then $\bigcap_mB_m\ne\emptyset$.
\end{enumerate}
For distinct $x,y\in K$ let $m(x,y)$ be the least $m\ge0$ such that $x$ and $y$ lie in different elements of $\mathcal{B}_m$, and put $d(x,y)=2^{-m(x,y)}$; put $d(x,x)=0$. Then $d$ is an ultrametric, $(K,d)$ is compact, and for every $m\ge0$:
\begin{enumerate}[label=\textup{(\roman*)}]
\item two points of $K$ lie in the same element of $\mathcal{B}_m$ if and only if their distance is less than $2^{-m}$; in particular, $\diam(\mathcal{B}_m,d)\le2^{-m-1}$ and $\#(K,d,2^{-m})=|\mathcal{B}_m|$;
\item $H_\mu(\mathcal{B}_m)\le I_{m+1}(\mu)\le H_\mu(\mathcal{B}_{m+1})$ for every $\mu\in\M(K)$; consequently, $\rid(K,d,\mu)=\liminf_{m\to\infty}H_\mu(\mathcal{B}_m)/m$.
\end{enumerate}
\end{lemma}

\begin{proof}
As the partitions are nested, two points lying in the same element of $\mathcal{B}_m$ lie in the same element of $\mathcal{B}_j$ for every $j\le m$. Hence two distinct points $x,y$ lie in the same element of $\mathcal{B}_m$ if and only if $m(x,y)>m$, that is, $d(x,y)<2^{-m}$; moreover, $d(x,y)>0$ by (a). If $x,y,z\in K$ satisfy $\max\{d(x,y),d(y,z)\}\le2^{-m}$ for some $m\ge1$, then $x,y$ and $y,z$, hence also $x,z$, lie in the same element of $\mathcal{B}_{m-1}$, so that $d(x,z)<2^{-m+1}$, that is, $d(x,z)\le2^{-m}$. As all distances are at most $1$, this proves the ultrametric inequality. Statement (i) follows, since $d$ takes values in $\{0\}\cup\{2^{-j}:\ j\ge0\}$ and a set is $2^{-m}$-separated if and only if it meets every element of $\mathcal{B}_m$ in at most one point.

Since every $\mathcal{B}_m$ is finite, $(K,d)$ is totally bounded by (i). If $(x_i)$ is a Cauchy sequence, then by (i), for every $m$ there is $B_m\in\mathcal{B}_m$ containing $x_i$ for all sufficiently large $i$. Then $B_0\supset B_1\supset\cdots$, and by (b) there is $x\in\bigcap_mB_m$; by (i), $d(x_i,x)<2^{-m}$ for all large $i$, so that $x_i\to x$. Thus $(K,d)$ is complete, hence compact.

For (ii), note that $\mathcal{B}_{m+1}$ is a partition of diameter at most $2^{-m-2}$, so that $I_{m+1}(\mu)\le H_\mu(\mathcal{B}_{m+1})$. Conversely, if $\cQ$ is a partition of $K$ with $\diam(\cQ,d)\le2^{-m-1}$, then any two points of an atom of $\cQ$ are at distance less than $2^{-m}$, so by (i) every atom of $\cQ$ is contained in an element of $\mathcal{B}_m$. Thus $\cQ$ refines $\mathcal{B}_m$ and $H_\mu(\cQ)\ge H_\mu(\mathcal{B}_m)$, which gives $I_{m+1}(\mu)\ge H_\mu(\mathcal{B}_m)$. The formula for $\rid(K,d,\mu)$ now follows from \eqref{eq:rid-dyadic}.
\end{proof}

\begin{remark}\label{rem:sharp-homeo}
In the situation of Lemma~\ref{lem:nested}, the elements of $\mathcal{B}_m$ are the open balls of radius $2^{-m}$, by (i). Hence a point $x$ is isolated if and only if $\{x\}\in\mathcal{B}_m$ for some $m$. If $K$ is infinite and all its points except one, say $p$, are isolated, then $(K,d)$ is homeomorphic to $K_\ast$. Indeed, let $\phi\colon K\to K_\ast$ be a bijection with $\phi(p)=0$. It is continuous at the isolated points, trivially, and at $p$, because every neighbourhood $V$ of $0$ in $K_\ast$ contains all but finitely many points of $K_\ast$, so that $\phi^{-1}(V)$ is the complement of a finite set of isolated points not containing $p$. As a continuous bijection between compact metric spaces, $\phi$ is a homeomorphism.
\end{remark}

\subsection{Accumulated levels}\label{subsec:levels}

We first construct the space $K_0$ of Theorem~\ref{thm:F}, in which the $n_m$ new points which appear at the scale $2^{-m}$ form a single level, as in Figure~\ref{fig:snowflakes}(a). The following lemma shows that it has the prescribed separation numbers and that, under the assumptions of Theorem~\ref{thm:F}, every probability measure on it has zero lower R\'enyi information dimension.

\begin{lemma}\label{lem:levels}
Let $S_0,S_1,\dots$ be pairwise disjoint finite sets with $|S_m|=n_m$, none of which contains the symbol $0$, and let $K_0=\{0\}\cup\bigcup_{m\ge0}S_m$; the set $S_m$ is the level of the scale $2^{-m}$. For $m\ge0$ let $\mathcal{B}_m$ consist of the singletons $\{x\}$, $x\in S_0\cup\dots\cup S_m$, and of the set $T_m=\{0\}\cup\bigcup_{j>m}S_j$. Then $(\mathcal{B}_m)_{m\ge0}$ satisfies the assumptions of Lemma~\ref{lem:nested}, and the resulting ultrametric $d_0$ satisfies $\#(K_0,d_0,2^{-m})=N_m$ for every $m\ge0$. If, moreover, $b_m\ge m$ for all sufficiently large $m$ and $\sum_{m:\,b_m>0}1/b_m=\infty$, then $\rid(K_0,d_0,\nu)=0$ for every $\nu\in\M(K_0)$, and therefore $\mdimH(K_0^{\Z},D_0,\sigma)=0$.
\end{lemma}

\begin{proof}
The partitions $\mathcal{B}_m$ are nested and separate the points of $K_0$, and a decreasing sequence $B_0\supset B_1\supset\cdots$ with $B_m\in\mathcal{B}_m$ either equals $(T_m)_{m\ge0}$, whose intersection is $\{0\}$, or is eventually constant and equal to a singleton. Moreover, $|\mathcal{B}_m|=1+n_0+\dots+n_m=N_m$. This proves the first assertion. Note that $d_0(x,y)=2^{-\min\{h(x),h(y)\}}$ for distinct $x,y\in K_0$, where $h(x)=j$ for $x\in S_j$ and $h(0)=\infty$.

Now fix $\nu\in\M(K_0)$ and put $H_m=H_\nu(\mathcal{B}_m)$. By Lemma~\ref{lem:nested}(ii), it suffices to show that $\liminf_mH_m/m=0$. For $m\ge1$ put $\alpha_m=\nu(S_m)$ and $\Delta_m=H_m-H_{m-1}$. If $n_m=0$, then $\mathcal{B}_m=\mathcal{B}_{m-1}$, so that $\Delta_m=0=\alpha_m$. If $n_m\ge1$, then $\mathcal{B}_m$ is obtained from $\mathcal{B}_{m-1}$ by splitting $T_{m-1}$ into $T_m$ and the singletons of $S_m$. Hence, with $\cE=\{S_m,K_0\setminus S_m\}$, the partition $\mathcal{B}_m$ refines $\mathcal{B}_{m-1}\vee\cE$; it is trivial on every element of $\mathcal{B}_{m-1}\vee\cE$ except $S_m$, on which it has $n_m$ elements. Therefore, as $n_m\le N_m$,
\begin{align}
0\le\Delta_m&=H_\nu(\mathcal{B}_m\mid\mathcal{B}_{m-1})\le H_\nu(\cE)+H_\nu(\mathcal{B}_m\mid\mathcal{B}_{m-1}\vee\cE)\notag\\
&\le H(\alpha_m)+\alpha_m\log n_m\le H(\alpha_m)+\alpha_mb_m.\label{eq:sharp-Delta}
\end{align}
Let $M_0\ge1$ be such that $b_m\ge m$ for all $m\ge M_0$. Since $\sum_m\alpha_m\le1$ and $H(t)\le C_0\sqrt t$ for $t\in[0,1]$ and some absolute constant $C_0$, the Cauchy--Schwarz inequality gives
\[
\sum_{m\ge M_0}\frac{H(\alpha_m)}{b_m}\le C_0\sum_{m\ge1}\frac{\sqrt{\alpha_m}}{m}\le C_0\Big(\sum_{m\ge1}\alpha_m\Big)^{1/2}\Big(\sum_{m\ge1}\frac1{m^2}\Big)^{1/2}<\infty.
\]
Together with \eqref{eq:sharp-Delta}, this yields
\begin{equation}\label{eq:sharp-sum}
\sum_{m\ge M_0}\frac{\Delta_m}{b_m}<\infty.
\end{equation}
Suppose, towards a contradiction, that there are $\eta>0$ and $M>M_0$ with $H_m\ge\eta m$ for all $m\ge M$. Let $w_m=1/b_m$ for $m\ge M_0$; as $(b_m)$ is nondecreasing, $(w_m)$ is nonincreasing, and $\sum_mw_m=\infty$ by assumption. Summation by parts gives, for $L>M$,
\begin{align*}
\sum_{m=M}^L\Delta_mw_m&=H_Lw_L-H_{M-1}w_M+\sum_{m=M}^{L-1}H_m(w_m-w_{m+1})\\
&\ge\eta Lw_L-H_{M-1}w_M+\eta\sum_{m=M}^{L-1}m(w_m-w_{m+1})\\
&=\eta\Big(Mw_M+\sum_{m=M+1}^{L}w_m\Big)-H_{M-1}w_M.
\end{align*}
The right-hand side tends to $\infty$ as $L\to\infty$, contradicting \eqref{eq:sharp-sum}. Hence $\liminf_mH_m/m=0$, that is, $\rid(K_0,d_0,\nu)=0$. The last assertion follows from Theorem~\ref{thm:A}.
\end{proof}

\subsection{Snowflakes and levels}\label{subsec:snow}

We now construct the space $K_\infty$ of Theorem~\ref{thm:F}, in which most of the new points are grouped into snowflakes and the remaining ones form levels, as described in Section~\ref{subsec:snow-idea}. Unlike Lemma~\ref{lem:levels}, the following lemma does not use the divergence of $\sum_m1/b_m$: it only requires $b_m/m\to\infty$.

\begin{lemma}\label{lem:snowflakes}
Assume that $b_m/m\to\infty$. Then there exists a countable compact ultrametric space $(K_\infty,d_\infty)$, consisting of a point $0$, finite snowflakes and levels as described in Section~\ref{subsec:snow-idea}, such that $\#(K_\infty,d_\infty,2^{-m})=N_m$ for every $m\ge0$ and $\rid(K_\infty,d_\infty,\lambda)\ge1$ for some $\lambda\in\M(K_\infty)$. Consequently, $\mdimH(K_\infty^{\Z},D_\infty,\sigma)=\infty$.
\end{lemma}

\begin{proof}
\emph{Idea.} We divide the scales into consecutive windows $W_k$, on which $b_m\ge2^{k+1}m$, and build one snowflake $\Gamma_k$ over each window: at every scale of $W_k$, the snowflake $\Gamma_k$ branches regularly and uses as many of the $n_m$ new points as possible, and the remaining new points form a level. At every scale at which the branching numbers jump, the current snowflake is at least half as large as the whole space, so that the uniform measure on it has entropy close to $b_m$. The measure $\lambda$ gives mass proportional to $2^{-k}$ to the uniform measure on $\Gamma_k$, and the condition $b_m\ge2^{k+1}m$ on $W_k$ ensures that $\lambda$ has entropy at least $m$ at every small scale $2^{-m}$.

\emph{Windows of scales.} For $k\ge1$ let $\tau_k$ be the least integer $M\ge1$ such that $b_m\ge2^{k+1}m$ for all $m\ge M$; it exists as $b_m/m\to\infty$, and $\tau_1\le\tau_2\le\cdots$. For every $m\ge1$ we have $b_m<2^{k+1}m$ for all large $k$, so that $\tau_k\to\infty$, and for $m\ge\tau_1$ we may define $\kappa(m)$ as the largest $k$ with $\tau_k\le m$. Then
\begin{equation}\label{eq:sharp-window}
b_m\ge2^{\kappa(m)+1}m\qquad\text{for all }m\ge\tau_1.
\end{equation}
For $k\ge1$ the \emph{window} $W_k=\{m:\ \tau_k\le m<\tau_{k+1}\}$ is a finite, possibly empty, set of consecutive integers, on which $\kappa=k$. Let $J$ be the set of those $k$ such that $n_m\ge1$ for some $m\in W_k$, and for $k\in J$ let $f_k$ be the least such $m$ and $e_k=\max W_k$. The intervals $[f_k,e_k]$, $k\in J$, are pairwise disjoint.

\emph{Jumps of the branching numbers.} Let $m\ge\tau_1$ with $3m>b_{\tau_1-1}$. Then there is $j\in[\tau_1,m]$ with $b_j-b_{j-1}\ge1$: otherwise $b_m-b_{\tau_1-1}<m-\tau_1+1\le m$, whereas $b_m\ge4m$ by \eqref{eq:sharp-window}, so that $3m<b_{\tau_1-1}$. For every such $j$ we have $N_j\ge2N_{j-1}$, and hence
\begin{equation}\label{eq:sharp-jump}
n_j\ge N_j/2\qquad\text{and}\qquad\log n_j\ge b_j-1;
\end{equation}
in particular $n_j\ge1$, so that $\kappa(j)\in J$. Thus $J\ne\emptyset$.

\emph{The snowflakes.} For $k\in J$ define integers $r_m,R_m\ge1$, $f_k\le m\le e_k$, by $r_{f_k}=R_{f_k}=n_{f_k}$ and
\[
r_m=1+\Big\lfloor\frac{n_m}{R_{m-1}}\Big\rfloor,\qquad R_m=R_{m-1}r_m\qquad(f_k<m\le e_k),
\]
and let $\Gamma_k=\prod_{m=f_k}^{e_k}\{0,1,\dots,r_m-1\}$, whose elements we write as words $x=(x_m)_{f_k\le m\le e_k}$. The snowflake $\Gamma_k$ is born at the scale $2^{-f_k}$, where it splits into $r_{f_k}$ branches, and at the scale $2^{-m}$, $f_k<m\le e_k$, each of its $R_{m-1}$ branches splits into $r_m$ smaller branches. Since $R_{f_k}=n_{f_k}$ and $r_m\ge n_m/R_{m-1}$ for $f_k<m\le e_k$, we have
\begin{equation}\label{eq:sharp-R}
R_m\ge n_m\qquad\text{for }k\in J\text{ and }f_k\le m\le e_k.
\end{equation}
Put $t_{f_k}=R_{f_k}$ and $t_m=R_m-R_{m-1}=R_{m-1}\lfloor n_m/R_{m-1}\rfloor$ for $f_k<m\le e_k$, and put $t_m=0$ if $m$ belongs to none of the intervals $[f_k,e_k]$, $k\in J$. Thus $t_m$ is the number of new branches created by the snowflakes at the scale $2^{-m}$. Then $0\le t_m\le n_m$ for every $m\ge0$, and
\begin{equation}\label{eq:sharp-count}
R_{\min\{m,e_k\}}=\sum_{j=f_k}^{\min\{m,e_k\}}t_j\qquad\text{for }k\in J\text{ and }m\ge f_k.
\end{equation}

\emph{The space.} For $m\ge0$ let $P_m$ be a set with $p_m=n_m-t_m$ elements, the level of the scale $2^{-m}$, and let $K_\infty$ be the disjoint union of $\{0\}$, the levels $P_m$, $m\ge0$, and the snowflakes $\Gamma_k$, $k\in J$. For $m\ge0$ let $\mathcal{B}_m$ consist of the following sets (see Figure~\ref{fig:partition}):
\begin{itemize}
\item the singletons $\{x\}$, $x\in P_0\cup\dots\cup P_m$;
\item for every $k\in J$ with $f_k\le m$, the branches $\{x\in\Gamma_k:\ x_j=y_j\text{ for }f_k\le j\le\min\{m,e_k\}\}$, $y\in\Gamma_k$;
\item the set $U_m=\{0\}\cup\bigcup_{j>m}P_j\cup\bigcup_{k\in J,\,f_k>m}\Gamma_k$.
\end{itemize}
\begin{figure}[ht]
\centering
\colorlet{cls}{green!55!black}
\def\flakeB#1#2#3#4#5#6#7#8{%
  \ifnum#5=#8\relax
    \pgfmathsetmacro{\rad}{#3*(1-0.4^#5)/0.6+0.1}%
    \draw[cls,thick,fill=green!25,fill opacity=0.35] (#1,#2) circle (\rad);%
  \fi
  \ifnum#5>0\relax
    \foreach \a in {1,...,#4}{%
      \pgfmathsetmacro{\ang}{#6+360*\a/#4}%
      \pgfmathsetmacro{\xx}{#1+#3*cos(\ang)}%
      \pgfmathsetmacro{\yy}{#2+#3*sin(\ang)}%
      \draw (#1,#2) -- (\xx,\yy);%
      \pgfmathsetmacro{\len}{0.4*#3}%
      \pgfmathtruncatemacro{\dep}{#5-1}%
      \pgfmathsetmacro{\rot}{\ang+#7}%
      \edef\next{\noexpand\flakeB{\xx}{\yy}{\len}{#4}{\dep}{\rot}{#7}{#8}}%
      \next
    }%
  \else
    \draw[fill=white] (#1,#2) circle (1.2pt);%
  \fi
}
\def\levelB#1#2#3#4#5{%
  \pgfmathsetmacro{\cx}{#1+#2}%
  \pgfmathsetmacro{\hs}{180-#3-6}\pgfmathsetmacro{\he}{180+#3+6}%
  \draw (\cx,0) ++(\hs:#2) arc (\hs:\he:#2);
  \pgfmathtruncatemacro{\km}{#4-1}%
  \foreach \i in {0,...,\km}{%
    \pgfmathsetmacro{\t}{180-#3+2*#3*\i/\km}%
    \ifnum#5=1\relax
      \draw[cls,thick,fill=green!25,fill opacity=0.35] (\cx,0) ++(\t:#2) circle (0.13);
    \fi
    \draw[fill=white] (\cx,0) ++(\t:#2) circle (1.3pt);
  }%
}
\begin{tikzpicture}[x=1cm,y=1cm,line cap=round,line join=round,scale=0.95]
  \levelB{0.2}{3.2}{24}{3}{1}
  \levelB{1.75}{2.1}{30}{4}{1}
  \draw[cls,thick,rounded corners=4pt,fill=green!25,fill opacity=0.25] (2.75,-1.05) rectangle (7.05,1.05);
  \levelB{3.05}{0.75}{42}{4}{0}
  \node at (3.95,0) {$\cdots$};
  \fill (4.9,0) circle (1.4pt) node[below=2pt] {$0$};
  \node at (5.85,0) {$\cdots$};
  \flakeB{6.6}{0}{0.2}{5}{2}{18}{0}{9}
  \flakeB{9.25}{0}{1.05}{4}{3}{0}{45}{1}
  \flakeB{12.85}{0.15}{1.25}{3}{2}{-30}{0}{0}
  \node[font=\small] at (1.2,-2.2) {$P_j$, $j\le m$};
  \node[font=\small] at (4.9,-2.2) {$U_m$};
  \node[font=\small] at (9.25,-2.2) {$\Gamma_k$, $f_k\le m<e_k$};
  \node[font=\small] at (12.85,-2.2) {$\Gamma_k$, $e_k\le m$};
\end{tikzpicture}
\caption{The partition $\mathcal{B}_m$ of $K_\infty$ in the proof of Lemma~\ref{lem:snowflakes}; its elements are shown in green. The points of the levels $P_j$, $j\le m$, and of the snowflakes $\Gamma_k$ with $e_k\le m$ form singletons; a snowflake $\Gamma_k$ with $f_k\le m<e_k$ is divided into its branches at the scale $2^{-m}$; and $0$, together with the levels and snowflakes born at smaller scales, forms the set $U_m$.}\label{fig:partition}
\end{figure}
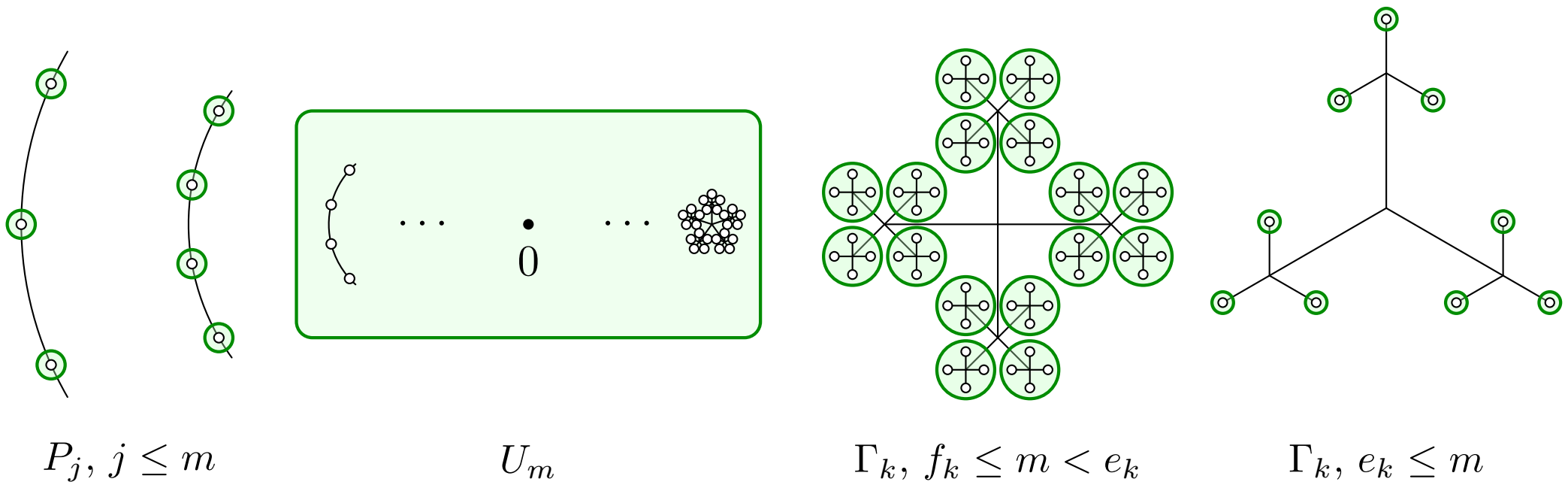

These partitions are nested and separate the points of $K_\infty$. A decreasing sequence $B_0\supset B_1\supset\cdots$ with $B_m\in\mathcal{B}_m$ either equals $(U_m)_{m\ge0}$, whose intersection is $\{0\}$, or is eventually contained in one of the finite sets $P_j$ or $\Gamma_k$; in the latter case it is eventually constant and equal to a singleton, as $\mathcal{B}_m$ contains the singletons of $P_j$ for $m\ge j$ and those of $\Gamma_k$ for $m\ge e_k$. For $k\in J$ and $m\ge f_k$, the snowflake $\Gamma_k$ is the union of $R_{\min\{m,e_k\}}$ elements of $\mathcal{B}_m$, all of the same cardinality. Hence, by \eqref{eq:sharp-count},
\[
|\mathcal{B}_m|=1+\sum_{j\le m}p_j+\sum_{j\le m}t_j=1+\sum_{j\le m}n_j=N_m.
\]
Lemma~\ref{lem:nested} now provides an ultrametric $d_\infty$ such that $(K_\infty,d_\infty)$ is a countable compact metric space and $\#(K_\infty,d_\infty,2^{-m})=N_m$ for every $m\ge0$.

\emph{The measure.} For $k\in J$ let $\nu_k$ be the uniform probability measure on the snowflake $\Gamma_k$, and put
\[
\lambda=\frac1Z\sum_{k\in J}2^{-k}\nu_k,\qquad Z=\sum_{k\in J}2^{-k}\le1.
\]
For $k\in J$ and $m\ge f_k$, the measure $\nu_k$ gives equal mass to the $R_{\min\{m,e_k\}}$ elements of $\mathcal{B}_m$ contained in $\Gamma_k$, so that $H_{\nu_k}(\mathcal{B}_m)=\log R_{\min\{m,e_k\}}$. In other words, $\nu_k$ gains entropy at every scale at which $\Gamma_k$ branches.

Let $m\ge\tau_1$ with $3m>b_{\tau_1-1}$, and let $m^\ast$ be the largest $j\in[\tau_1,m]$ with $b_j-b_{j-1}\ge1$, which exists by the above. Since $b_j-b_{j-1}<1$ for $m^\ast<j\le m$, we have $b_m-b_{m^\ast}<m$. Let $i=\kappa(m^\ast)\le\kappa(m)$. By \eqref{eq:sharp-jump}, $i\in J$ and $f_i\le m^\ast\le e_i$. Using Lemma~\ref{lem:entropy}(ii), the monotonicity of $(R_j)$, \eqref{eq:sharp-R} and \eqref{eq:sharp-jump}, we get
\begin{align*}
H_\lambda(\mathcal{B}_m)&\ge\frac{2^{-i}}{Z}H_{\nu_i}(\mathcal{B}_m)\ge2^{-\kappa(m)}\log R_{m^\ast}\ge2^{-\kappa(m)}\log n_{m^\ast}\\
&\ge2^{-\kappa(m)}\big(b_{m^\ast}-1\big)\ge2^{-\kappa(m)}\big(b_m-m-1\big).
\end{align*}
By \eqref{eq:sharp-window}, the right-hand side is at least $2m-2^{-\kappa(m)}(m+1)\ge(3m-1)/2\ge m$. Hence $H_\lambda(\mathcal{B}_m)\ge m$ for all sufficiently large $m$, and $\rid(K_\infty,d_\infty,\lambda)\ge1$ by Lemma~\ref{lem:nested}(ii). By Corollary~\ref{cor:C}(1), the supremum of $\rid(K_\infty,d_\infty,\cdot)$ over $\M(K_\infty)$ is infinite, and Theorem~\ref{thm:A} gives $\mdimH(K_\infty^{\Z},D_\infty,\sigma)=\infty$.
\end{proof}

\begin{proof}[Proof of Theorem~\ref{thm:F}]
Since $b_m/m\to\infty$, we have $b_m\ge m$ for all large $m$. Hence the accumulated levels $(K_0,d_0)$ of Lemma~\ref{lem:levels} and the mixture of snowflakes and levels $(K_\infty,d_\infty)$ of Lemma~\ref{lem:snowflakes} have the required properties. Moreover, in both spaces every point $x\ne0$ satisfies $\{x\}\in\mathcal{B}_m$ for all large $m$, so both spaces are homeomorphic to $K_\ast$ by Remark~\ref{rem:sharp-homeo}.
\end{proof}

\section*{Acknowledgements}
We thank Qiang Huo for useful discussions. He has independently developed an example answering Tsukamoto's question in the negative. C.L. gratefully acknowledges the support of the Institute of Mathematics of the Polish Academy of Sciences. Part of this work was carried out during his time at the Institute.

C.L. was supported by the National Natural Science Foundation of China
(Grant No.~12601341), the Doctoral Research Start-up Fund Project of Liaoning Province (Project No.~2026-BS-0032),  the
		Postdoctoral Fellowship Program and China Postdoctoral
		Science Foundation under Grant Number BX20250067, and the China Postdoctoral Science
		Foundation under Grant Number 2025M773074.

R.S. was supported by the National Natural Science Foundation of China Nos. 12571198 and 12231013

This work was partially supported by the Simons Foundation grant (award no. SFI-MPS-T-Institutes-00010825) and from State Treasury funds as part of a task commissioned by the Minister of Science and Higher Education under the project “Organization of the Simons Semesters at the Banach Center - New Energies in 2026-2028” (agreement no. MNiSW/2025/DAP/491).

\vspace{0.5cm} 
\begin{center}
    \includegraphics[width=0.8\textwidth]{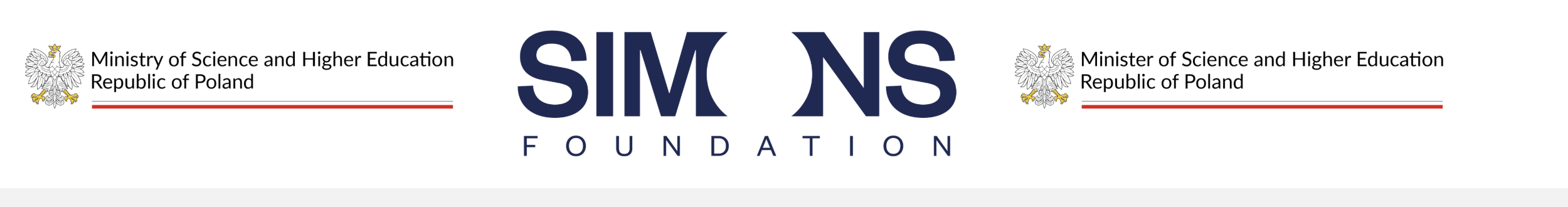}
\end{center}

\section*{Declaration on the use of AI}
AI tools were used for literature search, proofreading, restructuring and wording in earlier versions of the manuscript. The technical generalization from the construction of accumulated levels to that of accumulated snowflakes was performed with the use of an AI model. All other mathematical ideas were developed by the authors without the use of AI. The authors take full responsibility for the contents of the manuscript.


\end{document}